\documentclass[10pt,a4paper]{article}

\usepackage[utf8]{inputenc}
\usepackage[english]{babel}

\usepackage{amsmath}
\usepackage{amsfonts}
\usepackage{amssymb}
\usepackage{amsthm}

\usepackage{graphicx}
\usepackage[margin=2cm]{geometry}
\usepackage{paralist}
\usepackage{booktabs}

\usepackage{csquotes,etoolbox,keyval,ifthen,url,babel}
\usepackage[backend=biber, defernumbers=true, sorting=anyt, style=numeric-comp, maxbibnames=4, maxcitenames=2]{biblatex}

\usepackage{hyperref}
\hypersetup{                                
	colorlinks=true,         
	linkcolor=red,
	filecolor=cyan,      
	urlcolor=cyan,
	breaklinks=true
}

\newtheorem{theorem}{Theorem}

\newtheorem{example}{Example}

\counterwithin{theorem}{section}
\counterwithin{definition}{section}
\counterwithin{example}{section}
\counterwithin{lemma}{section}
\counterwithin{remark}{section}

\DeclareMathOperator{\dif}{d}

\allowdisplaybreaks

\title{On modifications of a uniformly convergent difference scheme for reaction--diffusion problem}
\author{Samir Karasulji\'c\footnote{corresponding author}\:$^{,\thinspace}$\footnote{University of Tuzla, Faculty of Sciences and Mathematics, 
		Univerzitetska br. 4, 75 000 Tuzla, Bosnia and Herzegovina, email:\texttt{samir.karasuljic@untz.ba,\: samir.karasuljic@gmail.com}} 
	and Irma Ibri\v simovi\'c \footnote{University of Tuzla, Faculty of Sciences and Mathematics, 
		Univerzitetska br. 4, 75 000 Tuzla, Bosnia and Herzegovina, email: \texttt{irma.ibrisimovic@untz.ba}}}
\date{}

\begin{document}

\maketitle 
	
\begin{abstract}
	In the present paper we consider the numerical solving of a semilinear singular--perturbation reaction--diffusion boundary--value problem having boundary layers. Two modifications of the existing difference scheme are made.   The first modification of the differential scheme simplified it, and it's shown the second order of convergence on a modified Shishkin mesh.  After that another modification is done in order to make their analysis easier as much as possible. Also, the second order of convergence are proven for this modification but on the Shishkin mesh. 	The numerical experiments are included in the paper,  which confirm the theoretical results. 
\end{abstract}
	
\section{Introduction}
In this paper we consider the following boundary value problem
\begin{gather}
  -\varepsilon^2y''+f(x,y)=0,\quad x\in(0,1),\label{uvod1}\\
   y(0)=0,\: y(1)=0,\label{uvod2}
\end{gather}
where $\varepsilon$ is a small positive perturbation parameter, i.e. $0<\varepsilon<1.$ We assume that the nonlinear function $f$ is continuously differentiable,  for $k\geqslant 2,$ $f\in C^{k}([0,1]\times\mathbb{R}),$ and that it has a strictly positive derivative with respect  to $y$ 
\begin{equation}\label{uvod3}
 \frac{\partial f}{\partial y}:= f_y\geqslant m>0,\quad (x,y)\in[0,1]\times\mathbb{R},
\end{equation}
where $m$ is a constant. The problem \eqref{uvod1}--\eqref{uvod2} under the condition \eqref{uvod3} has the unique solution, see Lorentz \cite{lorenz1982stability}. The exact solution of the problem \eqref{uvod1}--\eqref{uvod2} exhibits layers, in which has fast changes. These  layers are near the endpoints $x=0,$ and $x=1.$  Classical numerical methods are not suitable to apply on problems like the problem \eqref{uvod1}--\eqref{uvod2} and similar. There are problems with stability, i.e.  appear oscillatory solutions which are not realistic,  the cost of computing is high, a large number of mesh points is needed to get a satisfactory solution, and so on. 

The listed issues are some of the many others, and led to development methods which taking into account the features of singular--perturbation boundary--value problems. The goal is develop a method that behave good for any values of the perturbation parameter $\varepsilon.$ For such methods we are said to be $\varepsilon$--uniformly convergent.  Several  methods have been developed to overcome listed issues.  the two classes of methods most commonly used are: methods of fitted operator and methods of layer--adapted meshes.  The first class use an approximation of differential equation which taking account the presence a layer or layers, usually on an uniform mesh, while in the second one we use a simple approximation of a differential equation on specially tailored mesh.  These meshes are constructed highly dependent of the features a layer or layers.  

The approximations of differential equation for the first methods are more complicated than the approximations we use in the methods of layer-adapted meshes.   On the other hand, the situation with meshes  is reversed, uniform meshes are much simpler than layer--adapted meshes.  Usually, in difference schemes obtained by methods of fitted operators, appearing terms with exponential   functions, while in difference schemes obtained by methods of layer--adapted meshes corresponding  coefficients are functions of steps of mesh (a distances between neighboring mesh points).

Many authors have contributed on the numerical treatment of the problem \eqref{uvod1}--\eqref{uvod2} under different assumptions of the function $f,$ and as well as more general nonlinear problems. To avoid listing all authors individually, details of these results can be found in the monographs \cite{linss2010, miller1996, miller2000robust, stynes2008robust} and the references therein.

There were many constructed $\varepsilon$--uniformly convergent difference schemes of order 2 and higher. To achieve this goal, it is  quite enough use methods of layer--adapted meshes. Therefore it is necessary to use a not too complicated approximation of the differential equation and appropriate tailored  layer--adapted mesh.  It is shown many times in the listed literature.

In the paper  \cite{samir2022fitted, samir2026fitted} a difference scheme is constructed using by the method introduced by Boglaev \cite{boglaev1984approximate}, and shown the second--order convergence on a modified Shishkin mesh introduced by  Vulanovi\' c  \cite{vulanovic2001higher}. That difference scheme is a fitted difference scheme and belongs the  class of fitted operator methods, together with a modified Shishkin mesh it makes the analysis  a very  difficult. In another words two classes were mixed and this further complicates the analysis. 

In order to facilitate the analysis, in this paper we shall make some modifications of the difference scheme constructed in \cite{samir2022fitted}. These modifications will be made to simplify the difference schemes, and therefore their analysis. Of course, the goal of the constructing this method remain unchanged, the rate of convergence 2, but on simpler a difference scheme.

\section{Layer--adapted meshes }\label{mreze1}
A very important ingredients in the error analysis and constructing of layer--adapted meshes is a decomposition of the exact solution  $y$ to a layer $s$  and a regular component $r$, and estimates of the solution and his derivatives.  The following theorem holds.  

\begin{theorem} {\rm\cite{vulanovic1983numerical}} \label{theoremDecomposition} 
	The solution $y$ to problem \eqref{uvod1}--\eqref{uvod2} can be represented in the following way:
	\begin{equation*}
	y=r+s,
	\end{equation*}
	where for $j=0,1,...,k+2$ and $x\in[0,1]$ we have  that
	\begin{equation}
	\left|r^{(j)}(x)\right|\leq  C,
	\label{regularna}
	\end{equation}
	and
	\begin{equation}
	\left|s^{(j)}(x)\right|\leq  C \varepsilon^{-j}\left(e^{-\frac{x}{\varepsilon}\sqrt{m}}+e^{-\frac{1-x}{\varepsilon}\sqrt{m}}\right).
	\label{slojna}
	\end{equation}
	\label{teorema1}
\end{theorem}

It's a well--known fact that the exact solution to problems like \eqref{uvod1}--\eqref{uvod3} changes rapidly near the end points $x=0$ and $x=1.$  These layers are of an exponential type.  Many meshes have been constructed for the numerical solving problems having an layer or layers of an exponential type. In the present paper we shall use four different meshes. We will use the first and second meshes of the four presented in the theoretical analysis, as well as in numerical experiments, while we will use the last two meshes only in numerical experiments for comparison.


Let $N+1$ be the number of mesh points. These meshes 
\begin{equation}\label{mreze2}
	0=x_0<x_1<\ldots<x_N=1,
\end{equation}
we will get by using appropriate generating functions, i.e. $x_i=\psi(i/N),\: i=0,1,\ldots,N.$ The generating function are constructed as follows. 

The first mesh is Shishkin mesh \cite{shishkin1988grid}, the generating function for this mesh is 
\begin{equation}\label{meshShishkin1}
\psi(t)=\begin{cases}
4\lambda  t,\quad t\in[0,1/4] \\[4mm] 
\lambda+2(1-2\lambda)(t-1/4),\quad t\in[1/2,1/4],\\[4mm]
1-\psi(1-t),\quad t\in[1/2,1],
\end{cases}
\end{equation}
where $\lambda$ Shishkin mesh transition point by
\begin{equation}\label{shihskinTransitionPoint}
\lambda:=\min\left\{\frac{2\varepsilon\ln N}{\sqrt{m}},\frac{1}{4}\right\} .
\end{equation}

The second mesh is modified Shishkin mesh proposed by Vulanovi\'c \cite{vulanovic2001higher}, the generating function for this mesh is 
\begin{equation}\label{meshShishkin2}
\psi(t)=\begin{cases}
4\lambda t,\quad  t\in[0,1/4],\\[4mm]
p(t-1/4)^3+4\lambda t, \quad t\in[1/4,1/2],\\[4mm]
1-\psi(1-t),\quad t\in[1/2,1],
\end{cases}  
\end{equation}
where $p$ is chosen so that $\psi(1/2)=1/2.$ Note that $\psi\in C^{1}[0,1]$ with $\Vert\psi'\Vert_{\infty}\leqslant C,$ $\Vert\psi''\Vert_{\infty}\leqslant C.$ Therefore the mesh size $h_i=x_{i+1}-x_i,\,i=0,\ldots N-1$ satisfy (see \cite{linss2012approximation})
\begin{eqnarray}
h_i=\int_{i/N}^{(i+1)N}{\psi'(t)\dif t}\leqslant CN^{-1},\quad |h_{i+1}-h_i|=\left|\int_{i/N}^{(i+1)/N}{\int^{t+1/N}_{t}{\psi''(s) \dif s}}\right|\leqslant CN^{-2}.
\end{eqnarray}
The Shishkin mesh transition point $\lambda$ is the same as in the first Shishkin mesh, i.e. \eqref{shihskinTransitionPoint}.

The third mesh is modified Bakhvalov mesh also proposed by Vulanovi\'c \cite{vulanovic1983numerical}, the generating function for this mesh is 

\begin{equation}\label{meshVulanovic1}
\psi(t)=\begin{cases}
\mu(t):=\frac{a\varepsilon t}{q-t},\quad t\in[0,\alpha],\\[4mm]
\mu(\alpha)+\mu'(\alpha)(t-\alpha),\quad t\in[\alpha ,1/2],\\[4mm]
1-\psi(1-t),\quad t\in[1/2,1],
\end{cases}
\end{equation}
where $a$ and $q$ are constants, independent of $\varepsilon,$ such that $q\in(0,1/2),\:a\in(0,q/\varepsilon),$ and additionally $a\sqrt{m}\geqslant 2.$ The parameter 
$\alpha$ is the abscissa of the contact point of tangent line from $(1/2,1/2)$ to $\mu (t),$ and its value is 
\[\alpha =\frac{q-\sqrt{aq\varepsilon(1-2q+2a\varepsilon)}}{1+2a\varepsilon }.\]

The last but not least is the mesh proposed by Liseikin \cite{liseikin2018grid, liseikin2019compact}, and we will use 	its modification from \cite{liseikin2020numerical}. The generating function for this mesh is 

\begin{equation}\label{meshLiseikin1}
\psi( t,\varepsilon,a,k)=
\left\{
\begin{array}{ll}
\displaystyle c_1\varepsilon^k ((1-d t) ^{-1/a}-1), & t\in[0,1/4],\\[4mm]
\displaystyle c_1\Bigl[\varepsilon^{kan/(1+na)}-\varepsilon^k+d\frac{1}{a}\varepsilon^{ka(n-1)/(1+na)}(t-1/4 )+\\[4mm]
\frac{1}{2}d^2\frac{1}{a}\Bigl(\frac{1}{a}+1\Bigr)\varepsilon^{ka(n-2)/(1+na)}(t -1/4 )^2+c_0(t -1/4 )^{3}\Bigr], & t\in[1/4,1/2],\\[4mm]
1-\psi(1-t ,\varepsilon,a,k),& t\in[1/2,1],
\end{array}
\right .
\end{equation}
where $d=(1-\varepsilon^{ka/(1+na)})/(1/4),$ $a$ is a positive constant subject to $a\geq m_1 > 0$, and $a=1,$  $c_0>0$, $n=2,$ $k=1,$ $c_0=0,$   and
$
\tfrac{1}{c_1}=2\left[\varepsilon^{kan/(1+na)}-\varepsilon^k+\tfrac{d}{4a} \varepsilon^{ka(n-1)/(1+na)}\right.
\left.+ \tfrac{d^2}{2}\tfrac{1}{a}\Bigl(\frac{1}{a}+1\Bigr)\varepsilon^{ka(n-2)/(1+na)}(1/4 )^2+c_0(1/4)^{3}\right]
$
is chosen here.

\section{Difference schemes}

The first step in the numerical solving of the problem \eqref{uvod1}--\eqref{uvod3} is construction of a difference scheme, which generate a nonlinear system of equations. A solution of this nonlinear system  is a discrete numerical solution to a continuous problem.

In the paper \cite{boglaev1984approximate} Boglaev used the representation of the solution to the boundary problem via the green function to construct a difference scheme. After that, on modified Bakhvalov mesh he proved   the convergence of the rate 1 for constructed the difference scheme.  From that paper \cite{boglaev1984approximate} we have the following equality   
\begin{multline}
\frac{\beta}{\sinh(\beta h_{i-1})}y_{i-1}-\left(\frac{\beta}{\tanh(\beta h_{i-1})}+\frac{\beta}{\tanh(\beta h_i)} \right)y_i+\frac{\beta}{\sinh(\beta h_i)}y_{i+1}=
       \\\frac{1}{\varepsilon^2}\left[\int\limits_{x_{i-1}}^{x_{i}}{u_{i-1}^{II}(s)\psi(s,y(s))\dif s}+\int\limits_{x_{i}}^{x_{i+1}}{u_{i}^{I}(s)\psi(s,y(s))\dif s}\right], \:i=1,2,\ldots,N-1,
\label{konst1}
\end{multline}
\[y_0=0,\:\:y_N=0,\]
where 
\[u^{I}_{i}(x)=\frac{\sinh(\beta (x_{i+1}-x))}{\sinh(\beta h_{i})},\,u^{II}_i(x)=\frac{\sinh(\beta (x-x_i))}{\sinh(\beta h_i)},\:x\in[x_i,x_{i+1}],\: \beta=\frac{\sqrt{\gamma}}{\varepsilon}.\]
The function $\psi$ is defined by 
\[ \psi(x,y):=f(x,y)-\gamma y,\]
and $\gamma$ is such a constant, that  holds
\begin{equation}
\gamma\geqslant  f_y.
\label{konst3}
\end{equation}

We cannot explicitly calculate integrals on the right hand side \eqref{konst1}, because the function $y$ is unknown.  In \cite{boglaev1984approximate} the function $\psi$ was approximated on the interval $[x_{i-1}, x_i]\cup[x_i, x_{i+1}]$ by   $\psi(x_i, y(x_i)),$ i.e. the both integrals were calculated using the same value. In \cite{samir2015uniformlyconvergent, samir2015uniformly, karasuljic2019class}, the authors used this approach introduced by Boglaev to construct difference schemes. They succeeded in doing so, also it is proved the convergence rate 2 for that difference scheme on modified Shishkin mesh.  The main disadvantage of these difference scheme is quite complicated approximations of the function $\psi$ the authors used in that papers, which led to quite complicated differential schemes and unnecessarily complicated analysis.

It is reasonable to expect that a simpler approximation, but still correct, would lead to a simpler analysis of the differential scheme. For that reason, in \cite{samir2022fitted, samir2026fitted}, the authors approximated the function $\psi$ on the intervals $[x_{i-1},x_i],$ $i=1,2,\ldots, N$ by 
\begin{equation}
 \overline{\psi}_i=\frac{\psi(x_{i-1},\overline{y}_{i-1})+\psi(x_i,\overline{y}_i)}{2},
\label{konst2}
\end{equation} 
where $\overline{y}_i$ is an approximate value of the solution of the problem \eqref{uvod1}--\eqref{uvod3} at points $x_i.$

Putting \eqref{konst2} into \eqref{konst1}, and after some computation, the following difference scheme is obtained 

\begin{multline}  
\frac{\cosh(\beta h_{i-1})+1}{\sinh(\beta h_{i-1})}\overline{y}_{i-1}-\left(\frac{\cosh(\beta h_{i-1})+1}{\sinh(\beta h_{i-1})} 
     +\frac{\cosh(\beta h_{i})+1}{\sinh(\beta h_{i})}\right)\overline{y}_i+\frac{\cosh(\beta h_{i})+1}{\sinh(\beta h_{i})}\overline{y}_{i+1}\\
     -\frac{f_{i-1}+f_i}{\gamma}\cdot\frac{\cosh(\beta h_{i-1})-1}{\sinh(\beta h_{i-1})}-\frac{f_{i}+f_{i+1}}{\gamma}\cdot\frac{\cosh(\beta h_{i})-1}{\sinh(\beta h_{i})}=0,
\label{konst4}     
\end{multline}
where  $f_i=f(x_i,\overline{y}_i)$ and $\:i=1,\ldots,N-1.$

In the paper \cite{samir2026fitted} the difference scheme \eqref{konst4} is completely analyzed, the stability  and the uniform convergence of second order is proven. The analysis of error is much simpler than the ones done in  \cite{samir2015uniformlyconvergent, samir2015uniformly, karasuljic2019class}, but it  is stil  full of technicalities, that is because in the coefficients of difference scheme figure exponential function (sinus and cosine hyperbolic). That is a reason why the authors used a modified Shishkin mesh generated by the function \eqref{meshShishkin2}.

To overcome these difficulties  we will done two modifications of the difference scheme \eqref{konst4}, to make the analysis and computing as simple as possible. 

\subsection{First modification}
Because of the reasons  mentioned above, we can approximate the hyperbolic functions  appeared in \eqref{konst4}, with several terms of their Taylor expansions,  in order to eliminate them from the difference scheme. Precisely, we use the approximations 
\begin{align*}
\sinh x&\approx  x,\\
\cosh x&\approx 1+ x^2/2.
\end{align*}
Now, putting these approximations into the difference scheme  \eqref{konst4} instead of $\sinh \beta h_k,\,\cosh \beta h_k,\,k\in\{i-1,i\},$ we get 
\begin{multline}\label{konst5}
\frac{2+\frac{\beta^2 h^2_{i-1} }{2}}{\beta h_{i-1}}(\tilde{y}_{i-1}-\tilde{y}_i)
  -\frac{2+\frac{\beta^2 h^2_{i} }{2}}{\beta h_{i}}(\tilde{y}_{i}-\tilde{y}_{i+1}) 
   -\frac{f(x_{i-1},\tilde{y}_{i-1})+f(x_i,\tilde{y}_i)}{2\gamma}\beta h_{i-1} \\
    -\frac{f(x_{i},\tilde{y}_{i})+f(x_{i+1},\tilde{y}_{i+1})}{2\gamma}\beta h_{i} =0,\:i=1,\ldots,N-1,
\end{multline} 
where 
\begin{equation}\label{numericalSolution1}
\tilde{y}=(\tilde{y}_0, \tilde{y}_1,\ldots,\tilde{y}_N)^T,\quad  \tilde{y}_0=y(0),\: \tilde{y}_N=y(1). 
\end{equation} 
is a discrete numerical solution to the problem \eqref{uvod1}--\eqref{uvod3}.

\paragraph{Stability} The difference scheme generates a system of nonlinear equations by solving which we get a numerical solution to the problem \eqref{uvod1}--\eqref{uvod3}. The next task is to establish the existence and uniqueness of this numerical solution, as well the stability of this method.  To fulfill that assignments, we define the discrete operator  
\begin{equation}\label{operator6a}
 Tu=(Tu_0,\,Tu_1,\ldots,Tu_n)^T,
\end{equation}
where
\begin{align}\label{operator6b}
Tu_0&=-u_0\nonumber\\
Tu_i&=\frac{2\gamma}{\beta h_{i-1}+\beta h_i}\left[\frac{2+\frac{\beta^2 h^2_{i-1} }{2}}{\beta h_{i-1}}(u_{i-1}-u_i) 
                       -\frac{2+\frac{\beta^2 h^2_{i} }{2}}{\beta h_{i}}(u_{i}-u_{i+1})  \right. \\
    &\quad  \left. -\frac{f(x_{i-1},u_{i-1})+f(x_i,u_i)}{2\gamma}\beta h_{i-1} -\frac{f(x_{i},u_{i})+f(x_{i+1},u_{i+1})}{2\gamma}\beta h_{i}\right],\:i=1,\ldots,N-1 \nonumber\\
Tu_n&=-u_n. \nonumber
\end{align}
Also, for this discrete operator holds
\begin{equation}
T \tilde{y}=0,
\label{operator6c}
\end{equation}
where $\tilde{y}$ given by \eqref{numericalSolution1} is the numerical solution  of the problem \eqref{uvod1}--\eqref{uvod3}, obtained by using the difference scheme \eqref{konst5}.  

Let us formulate and prove the following theorem on stability.

\begin{theorem}\label{thereomStability2}
	The discrete problem \eqref{operator6a}--\eqref{operator6c} has a unique solution $\tilde{y}$ for $\gamma\geqslant f_y.$ Moreover, for every $v,\,w\in\mathbb{R}^{(N+1)\times (N+1)}$ we have the following stability inequality 
	\begin{equation}\label{thereomStability2a}
	   \left\| v-w\right\|\leqslant C\left\| Tv-Tw\right\|.
	\end{equation} 
\end{theorem}

\paragraph{Uniform convergence} In the sequel of the paper we deal with a very important topic which raise in development and applications as well, that is the value of the  error.  For the analysis applied in the rest of paper, it is sufficient to consider the interval $[0, 1/2]$—specifically, the subintervals $[0, \lambda]$ and $[\lambda, 1/2]$. On the interval $[0, 1/2]$,  the term $\varepsilon^{-j}e^{-(1-x)\sqrt{m}/\varepsilon}$ of the layer component $s$ from the estimate \eqref{slojna} can be omitted since is negligible.  We assume that $\varepsilon\leqslant \frac{1}{N},$ also.  
\begin{theorem}\label{theoremConvergence2}
	The discrete problem \eqref{operator6a}--\eqref{operator6c} on the  modified Shishkin mesh generated by \eqref{meshShishkin2} from Section \ref{mreze1} is uniformly convergent with respect $\varepsilon$ and 
	\begin{equation*}
	\max_i\left|y(x_i)-\tilde{y}_i\right|\leqslant C 
	\left\{\begin{array}{ll}
	\left(\ln^2 N\right)/N^2,&i=0,\ldots,N/4-1,\\\\
	 1/N^2,& i=N/4,\ldots,3N/4,\\\\
	\left(\ln^2 N\right)/N^2,& i=3N/4+1,\ldots,N,
	\end{array}   
	\right.
	\end{equation*}
	where $y(x_i)$ is the value of the exact solution, while $\tilde{y}_i$ is the value of the numerical solution  of the problem \eqref{uvod1}--\eqref{uvod3} in the mesh point $x_i,$ respectively, and $C>0$ is a constant independent of $N$ and $\varepsilon.$
\end{theorem}

Let us now prove the uniform--convergence of the difference scheme \eqref{konst5} on the Shishkin mesh \eqref{meshShishkin1}, which is simpler than the modified Shishkin mesh \eqref{meshShishkin2}.
\begin{theorem}\label{theoremConvergence3}
	The discrete problem \eqref{operator6a}--\eqref{operator6c} on the Shishkin mesh generated by \eqref{meshShishkin1} from Section \ref{mreze1} is uniformly convergent with respect $\varepsilon$ and 
	\begin{equation*}
	\max_i\left|y(x_i)-\tilde{y}_i\right|\leqslant C 
	\left\{\begin{array}{ll}
	\left(\ln^2 N\right)/N^2,&i=0,\ldots,N/4-1,3N/4+1,\ldots N,\\\\
	1/N^2,& i=N/4+1,\ldots,3N/4-1,\\\\
	1/N,& i=N/4,\;3N/4,
	\end{array}   
	\right.
	\end{equation*}
	where $y(x_i)$ is the value of the exact solution, while $\tilde{y}_i$ is the value of the numerical solution  of the problem \eqref{uvod1}--\eqref{uvod3} in the mesh point $x_i,$ respectively, and $C>0$ is a constant independent of $N$ and $\varepsilon.$
\end{theorem}

\subsection{Second modification}

Based on the proof of Theorem \ref{theoremConvergence3}, we conclude that the second order of convergence, for the difference scheme \eqref{konst5} on Shishkin mesh, is achieved in all the mesh points except for $i=N/4,$ and $3N/4.$ In the estimate \eqref{estimate8} appearing  the difference $h_i-h_{i-1}.$ Since, the mesh point  $x_{N/4}$  is a transition point, $h_{N/4-1}$ is step size of a fine part mesh, while $h_{N/4}$ is a step size of coarse part mesh. It is mean that order  are $\mathcal{O}(\varepsilon\ln N/N)$ and $\mathcal{O}(1/N)$ of the step size $h_{N/4-1}$ and $h_{N/4},$ respectively.  The preceding fact implies that $h_{N/4}-h_{N/4-1}\leqslant C/N,$ holds and this difference is the only reason why convergence of order 2 cannot be proved by applied method on Shishkin mesh.

Taking into account above mentioned,  in order to prove order of convergence 2 on Shishkin mesh \eqref{meshShishkin1} we have to modify the difference scheme \eqref{konst5} on the following way

\begin{align}
&\frac{2+\frac{\beta^2 h^2_{i-1} }{2}}{\beta h_{i-1}}(\hat{y}_{i-1}-\hat{y}_i)
-\frac{2+\frac{\beta^2 h^2_{i} }{2}}{\beta h_{i}}(\hat{y}_{i}-\hat{y}_{i+1}) 
-\frac{f(x_{i-1},\hat{y}_{i-1})+f(x_i,\hat{y}_i)}{2\gamma}\beta h_{i-1} \nonumber\\
&\hspace{2cm}-\frac{f(x_{i},\hat{y}_{i})+f(x_{i+1},\hat{y}_{i+1})}{2\gamma}\beta h_{i} =0,\:i\in\{ 1,\ldots,N-1\}\setminus\{N/4,\,3N/4\} \nonumber\\
&\frac{2\varepsilon^2}{h_{i-1}+h_i}\left(\frac{\hat{y}_{i-1}-\hat{y}_i}{h_{i-1}}-\frac{\hat{y}_i-\hat{y}_{i+1}}{h_i}\right)-f(x_i,\hat{y}_i)=0,\:i=N/4,\;3N/4, \label{konst6}
\end{align}
where $\hat{y}=(\hat{y}_0,\ldots,\ldots,\hat{y}_N)^T
,$ and $\hat{y}_0=y(0),\, \hat{y}_N=y(1).$

\paragraph{Stability}
The appropriate discrete operator has the form 
\begin{equation}\label{operator7a}
  Tu=(Tu_0,\,Tu_1,\ldots,Tu_N)^T,
\end{equation} 
where
\begin{align}
Tu_0&=-u_0 \nonumber\\
Tu_i&=\frac{2\gamma}{\beta h_{i-1}+\beta h_i}\left[\frac{2+\frac{\beta^2 h^2_{i-1} }{2}}{\beta h_{i-1}}(u_{i-1}-u_i)
-\frac{2+\frac{\beta^2 h^2_{i} }{2}}{\beta h_{i}}(u_{i}-u_{i+1})-\frac{f(x_{i-1},u_{i-1})+f(x_i,u_i)}{2\gamma}\beta h_{i-1}    
                    \right.\nonumber\\
&\hspace{1cm}\left. -\frac{f(x_{i},u_{i})+f(x_{i+1},u_{i+1})}{2\gamma}\beta h_{i}\right],\:i\in\{1,2,\ldots N-1\}\setminus\{N/4,3N/4\},  \label{operator7b}    \\
Tu_i&=\frac{2\varepsilon^2}{h_{i-1}+h_i}\left(\frac{u_{i-1}-u_i}{h_{i-1}}-\frac{u_i-u_{i+1}}{h_i}\right)
                  -f(x_i,u_i),\:i\in\{N/4,3N/4\}  \nonumber \\
Tu_N&=-u_N.      \nonumber                                 
\end{align} 
Again, we have that 
\begin{equation}  \label{operator7c}
T\hat{y}=0,
\end{equation} 
where $\hat{y}=(\hat{y}_0,\,\hat{y}_1,\;\ldots,\hat{y}_n)^T$  is the numerical solution to the problem \eqref{uvod1}--\eqref{uvod3}, obtained by using the difference scheme \eqref{konst6}.

\begin{theorem} 
 	\label{thereomStability3}
 	The discrete problem \eqref{operator7a}--\eqref{operator7c} has a unique solution $\hat{y}$ for $\gamma\geqslant f_y.$ Moreover, for every $v,\,w\in\mathbb{R}$ we have the following stability inequality 
 	\begin{equation}\label{thereomStability3a}
 	   \left\| v-w\right\|\leqslant C\left\| Tv-Tw\right\|.
 	\end{equation} 
\end{theorem}

\paragraph{Uniform convergence}
As in the previous part of the paper, since stability has been proven, and in order to prove convergence, it remains to show consistency. Let us state and prove  the convergence theorem. 

\begin{theorem}\label{theoremConvergence4}
	The discrete problem \eqref{operator7a}--\eqref{operator7c} on the Shishkin mesh \eqref{meshShishkin1} from Section \ref{mreze1} is uniformly convergent with respect $\varepsilon$ and 
	\begin{equation*}
	\max_i\left|y(x_i)-\hat{y}_i\right|\leqslant C 
	\left\{\begin{array}{ll}
	\left(\ln^2 N\right)/ N^2,&i=0,\ldots,N/4-1 ,3N/4-1 ,\ldots N,\\\\
	1/N^2,& i=N/4,\ldots,3N/4,
	\end{array}   
	\right.
	\end{equation*}
	where $y(x_i)$ is the value of the exact solution, $\hat{y}_i$ is the value of the numerical solution  of the problem \eqref{uvod1}--\eqref{uvod3} in the mesh point $x_i,$ respectively, and $C>0$ is a constant independent of $N$ and $\varepsilon.$
\end{theorem}

\section{Numerical experiments}
In this section we present numerical results to confirm the theoretical findings.  In these numerical experiments we test the difference schemes \eqref{konst5}, \eqref{konst6} and compare them with the difference scheme \eqref{konst4}. To calculate the numerical solutions we use four different layer-adapted meshes generated by the functions  \eqref{meshShishkin1}, \eqref{meshShishkin2}, \eqref{meshVulanovic1} and \eqref{meshLiseikin1}. As mentioned the first two meshes have been used in theoretical analysis, while modified Bakhvalov mesh introduced by Vulanovi\'c and comprehensive Liseikin mesh we use for comparison.

In order to confirm the theoretical results shown and compare them, the nodal error $E_N$ and the rate of convergence Ord were calculated. To do this, numerical solutions were calculated for the value of the parameter $\varepsilon$ in the range from $2^{-3}$ to $2^{-40}$ and for the number of grid points $N$ from $2^4$ to $2^{12}$ or from $2^{4}$ to $2^{11}.$  The values of $E_N$ and Ord were calculated on the usual way.  When the exact solution $y(x)$ to problem \eqref{uvod1}--\eqref{uvod3} is available, the maximum nodal error is calculated as:
$$E_N = \max_{0 \leqslant i \leqslant N} |y(x_i) - y_{N,i}|.$$ 
Here, $y(x_i)$ represents the exact solution at the mesh point $x_i$, while  $y_{N,i}$ denotes the value of  the numerical solution in the same mesh point $x_i.$ 

In cases where the exact solution is unknown, we use the double--mesh principle to estimate the error:
$$E_N = \max_{0 \leqslant i \leqslant N} |y_{2N,2i} - y_{N,i}|,$$
where $y_{N,i}$ is the numerical solution obtained on a mesh with $N$ intervals at the mesh point $x_i$, and $y_{2N,2i}$ is the numerical solution evaluated at the corresponding points on a nested mesh with $2N$ intervals. 
The rate of convergence of modified Bakhvalov and comprehensive Liseikin mesh is then calculated by:
$$\text{Ord} = \frac{\ln(E_N) - \ln(E_{2N})}{\ln 2}.$$

When using the Shishkin mesh and its modifications with a known exact solution to problem \eqref{uvod1}--\eqref{uvod3}, the error $E_N$ is evaluated analogously to the Liseikin or modified Bakhvalov mesh. Conversely, if the exact solution is unavailable, both the error $E_N$ and the numerical rate of convergence $\text{Ord}$ are computed via the double--mesh method (see \cite{doolan1980uniform}):
\begin{equation*}
E_N = \max_{0 \leqslant i \leqslant N} | \tilde{u}_{2N,2i} - u_{N,i} |,
\end{equation*}
where $u_{N,i}$ denotes the numerical solution obtained on a mesh with $N$ subintervals at the grid point $x_i$. The term $\tilde{u}_{2N,2i}$ represents the numerical solution on a mesh with $2N$ subintervals evaluated at the same point, where the transition parameter has been slightly modified to:
\begin{equation*}
\tilde{\alpha}_{Sh} = \min\left\{ 1/4, \, 4\gamma_0^{-1} \varepsilon \ln(N/2) \right\}.
\end{equation*}
This specific adjustment ensures that the mesh points of the coarse grid perfectly coincide with those of the fine grid. In both scenarios involving the Shishkin-type meshes (regardless of whether the exact solution is known), the numerical rate of convergence is determined by:
\begin{equation*}
\text{Ord} = \frac{\ln E_N - \ln E_{2N}}{\ln \frac{2k}{k+1}}, \quad k=5, \dots, 12.
\end{equation*}

\newpage

\begin{example}
  We consider the following  boundary value problem 
      \begin{equation}
    	-\varepsilon ^2y''+y+\cos^2\pi x+2\varepsilon ^2\pi^2\cos^2\pi x=0, \quad  x\in\left(0,1\right),
    	\label{problem1a}
    	\end{equation}
    	\begin{equation}
    	y(0)=0,\: y(1)=0.
    	\label{problem1b}
    	\end{equation}
    	The exact solution of this problem is
    	\begin{equation}
    	y(x)=\dfrac{e^{-\frac{x}{\varepsilon}}+e^{\frac{x}{\varepsilon}}}{1+e^{-\frac{1}{\varepsilon}}}-\cos^2\pi x.
    	\label{problem1c}
    	\end{equation} 	
We have $f_y(x,y)=1.$ The nonlinear  system was solved using the initial condition $-0.5.$ 
\end{example}

\begin{figure}[!h] \centering
	\includegraphics[scale=0.4]{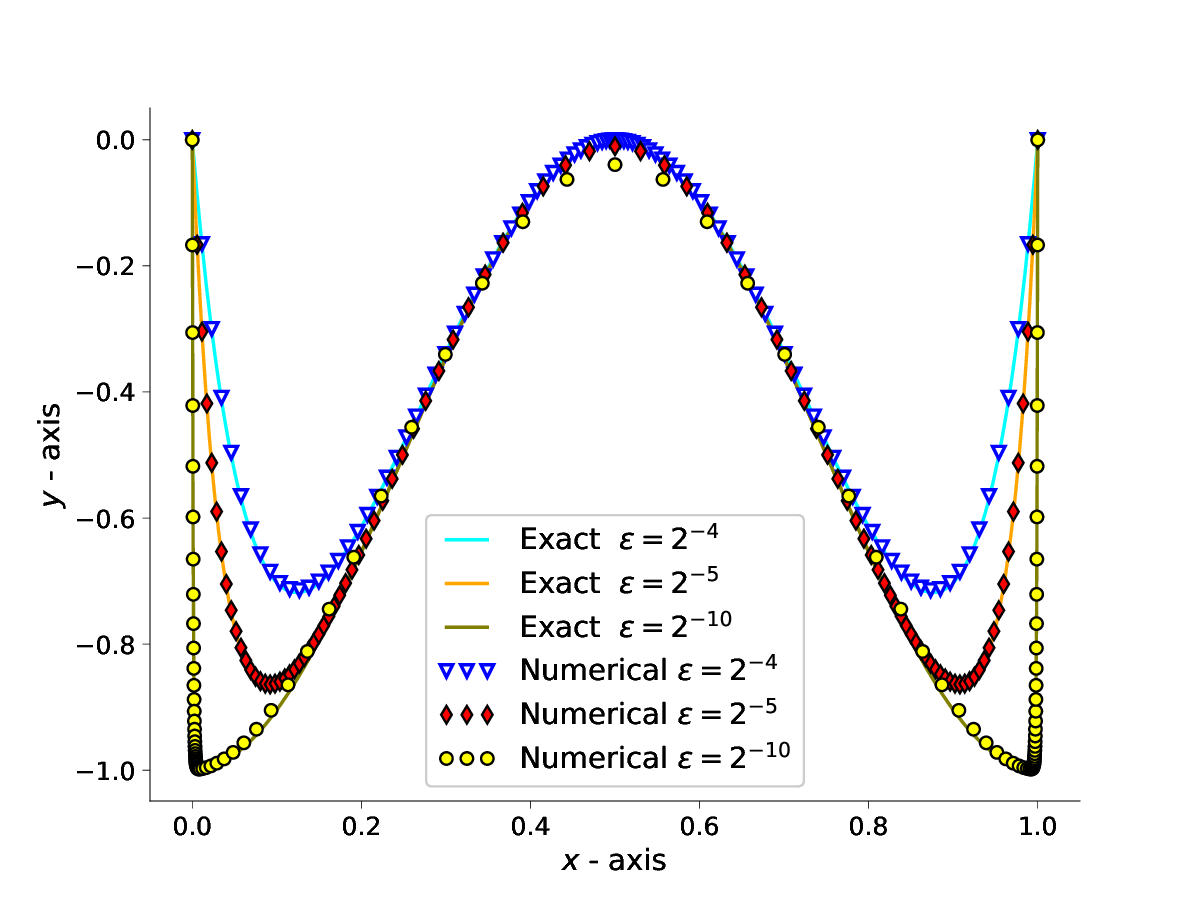} 
	\includegraphics[scale=0.4]{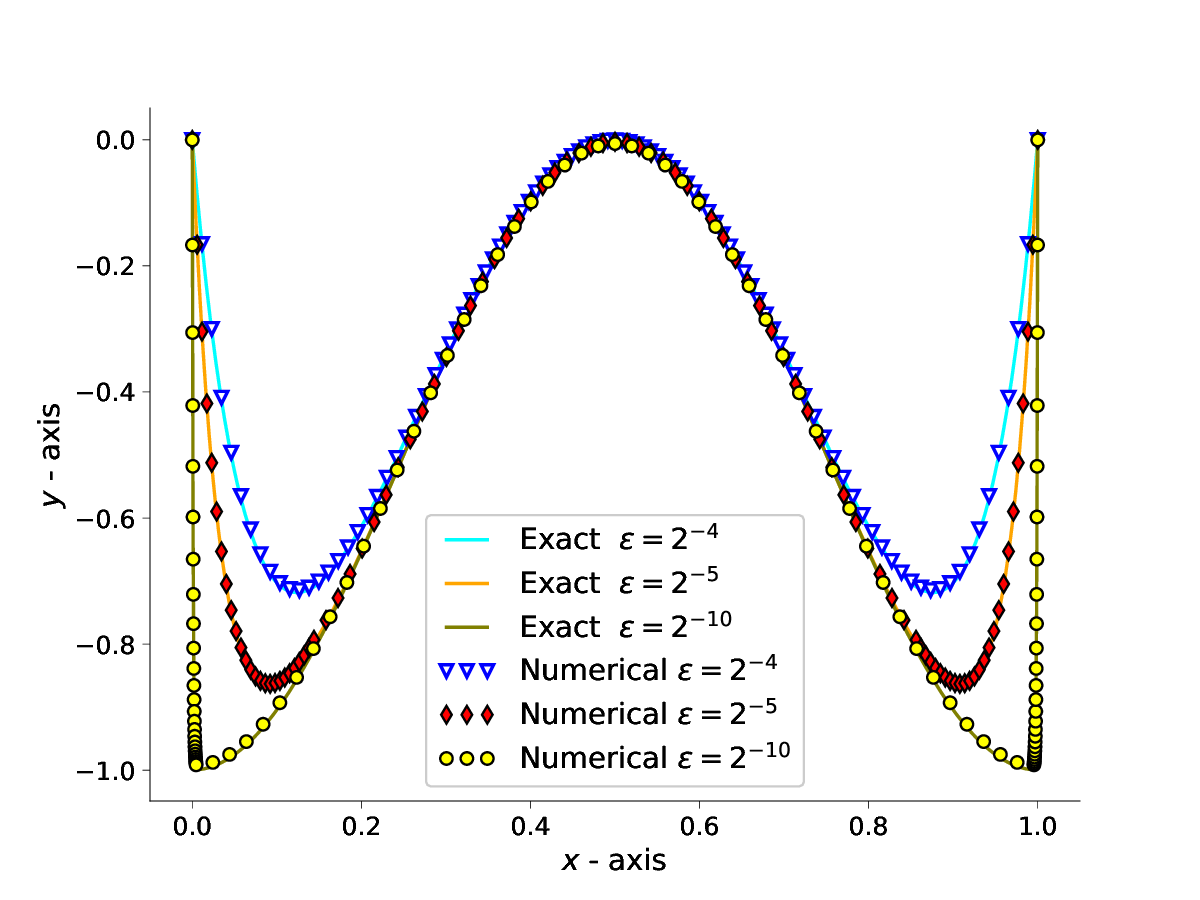} 
	\caption{The graphs of the numerical solutions on modified Shishkin mesh -- (left), on Shishkin mesh -- (right) obtained on the difference scheme \eqref{konst5} and the exact solutions for various values of the parameter $\varepsilon$}
	\label{figure1a}
\end{figure}

\begin{figure}[!h] \centering
	\includegraphics[scale=0.4]{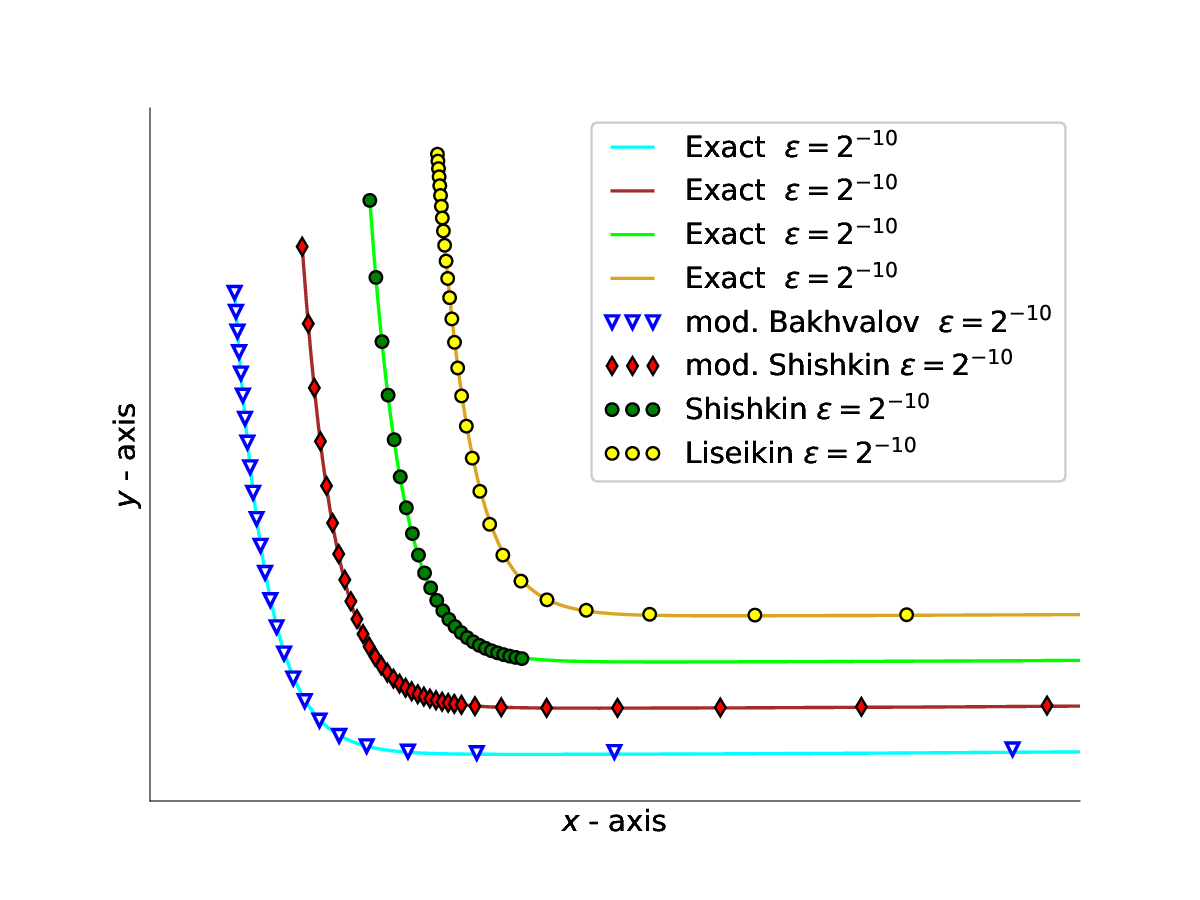}
	\includegraphics[scale=0.4]{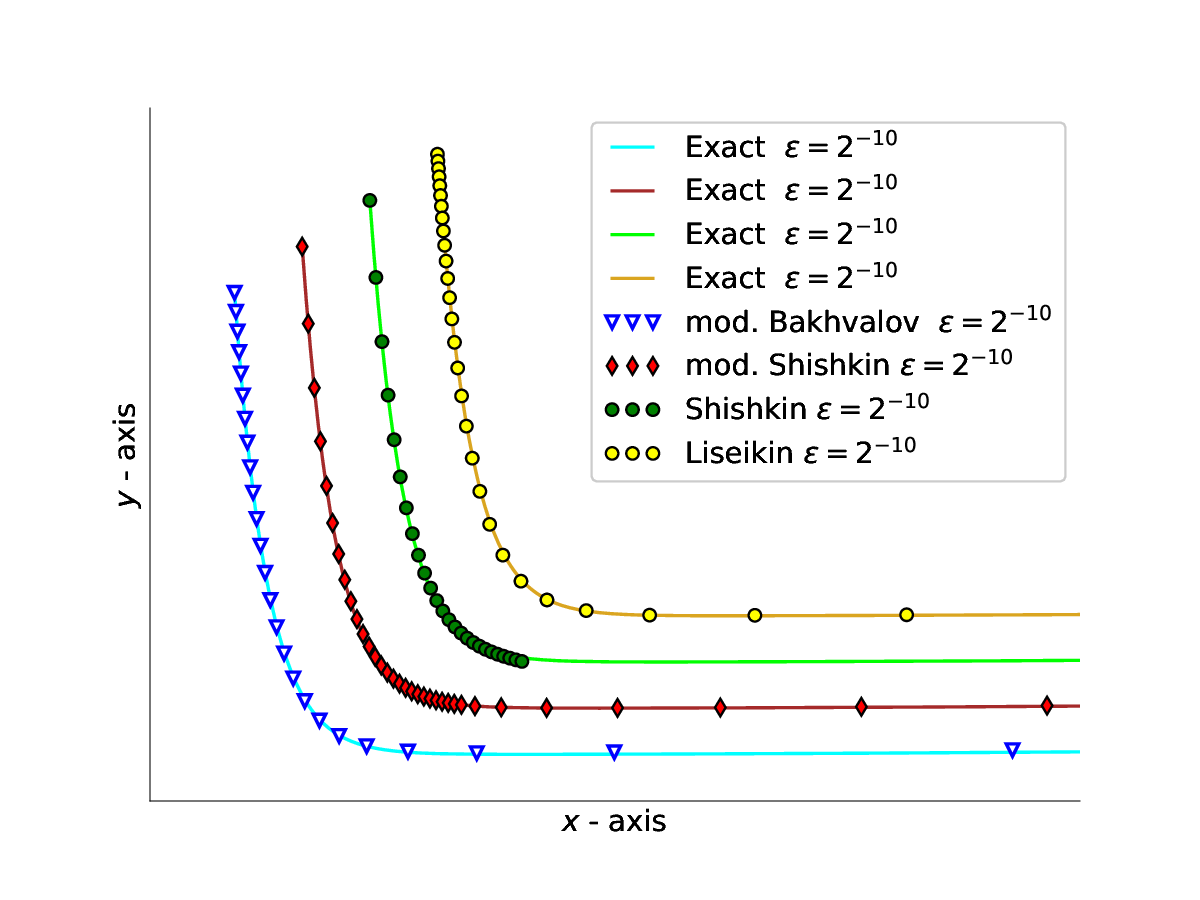}
	\caption{The graphs od enlarged views of the layer near $x=0$ of the exact solutions and the numerical solutions obtained by using the difference scheme \eqref{konst5} -- (right) and the difference scheme \eqref{konst6} -- (left)}
	\label{figure1b}
\end{figure}

The graphics of the numerical and exact solutions, for various values of the parameter $\varepsilon$ are on Figure  \ref{figure1a}, while fragments of these solutions on Figure \ref{figure1b}. The values of $E_N$ and Ord are in Tables \ref{table1a}, \ref{table1b} and \ref{table1c}. 

\newpage

\begin{table*}[!h]\centering	\tiny
	\begin{tabular}{c cc cc cc cc cc cc}
		\toprule 
		
		\multicolumn{1}{c}{} 
		& \multicolumn{2}{c}{$2^{-3}$}   
		& \multicolumn{2}{c}{$2^{-5}$} 
		& \multicolumn{2}{c}{$2^{-10}$} 
		& \multicolumn{2}{c}{$2^{-20}$}  
		& \multicolumn{2}{c}{$2^{-30}$}
		& \multicolumn{2}{c}{$2^{-40}$}\\
		
		\cmidrule(r{\tabcolsep}){2-3} 
		\cmidrule(r{\tabcolsep}){4-5} 
		\cmidrule(r{\tabcolsep}){6-7}
		\cmidrule(r{\tabcolsep}){8-9}
		\cmidrule(r{\tabcolsep}){10-11}
		\cmidrule(r{\tabcolsep}){12-13}
		
		\multicolumn{1}{c}{$N$}
		& \multicolumn{1}{c}{$E_n$}
		& \multicolumn{1}{c}{Ord }
		& \multicolumn{1}{c}{$E_n$}
		& \multicolumn{1}{c}{Ord }
		& \multicolumn{1}{c}{$E_n$}
		& \multicolumn{1}{c}{Ord }
		& \multicolumn{1}{c}{$E_n$}
		& \multicolumn{1}{c}{Ord }
		& \multicolumn{1}{c}{$E_n$}
		& \multicolumn{1}{c}{Ord }\\
		\midrule
		
		$2^{4}$   &6.590e-2 &3.02 &1.469e-1 &1.83 &1.678e-1 &2.50 &1.706e-1 &2.48 &1.706e-1 &2.48 &1.706e-1 &2.48 \\ 
		$2^{5}$   &1.593e-2 &2.87 &6.209e-2 &2.74 &5.172e-2 &2.26 &5.305e-2 &2.31 &5.305e-2 &2.31 &5.305e-e &2.31 \\ 
		$2^{6}$   &3.670e-3 &2.75 &1.530e-2 &2.86 &1.627e-2 &1.98 &1.626e-2 &1.99 &1.626e-2 &1.99 &1.626e-2 &1.99 \\ 
		$2^{7}$   &8.325e-4 &2.66 &3.262e-3 &2.76 &5.576e-3 &1.98 &5.575e-3 &1.98 &5.575e-3 &1.98 &5.576e-2 &1.98 \\ 
		$2^{8}$   &1.869e-4 &2.61 &6.934e-4 &2.65 &1.836e-3 &2.00 &1.836e-3 &2.00 &1.836e-3 &2.00 &1.836e-3 &2.00 \\ 
		$2^{9}$   &4.153e-5 &2.57 &1.505e-4 &2.55 &5.820e-4 &2.00 &5.819e-4 &2.00 &5.819e-4 &2.00 &5.819e-4 &2.00 \\ 
		$2^{10}$  &9.126e-6 &2.55 &3.348e-5 &2.46 &1.797e-4 &2.00 &1.797e-4 &2.00 &1.797e-4 &2.00 &1.797e.4 &2.00 \\
		$2^{11}$  &1.981e-6 &2.53 &7.659e-6 &2.37 &5.438e-5 &2.00 &5.438e-5 &2.00 &5.438e-5 &2.00 &5.438e-5 &2.00 \\
		$2^{12}$  &4.249e-7 &-    &1.815e-6 &-    &1.618e-5 & -   &1.618e-5 & -   &1.618e-5 &-    &1.618e-5 &-  \\
		\midrule \\
		& & & & & & mesh \eqref{meshShishkin1}& & & & & &\\
		\midrule  
		
		$2^{4}$   &2.349e-1 &2.68 &3.860e-1 &1.72 &4.453e-1 &1.45 &4.339e-1 &1.42 &4.533e-1 &1.42 &4.533e-1 &1.42 \\ 
		$2^{5}$   &6.662e-2 &3.00 &1.718e-1 &2.37 &2.242e-1 &1.92 &2.317e-1 &1.89 &2.317e-1 &1.89 &2.317e-1 &1.89 \\ 
		$2^{6}$   &1.434e-2 &3.00 &5.098e-2 &2.68 &8.388e-2 &2.20 &8.802e-2 &2.18 &8.802e-2 &2.18 &8.802e-2 &2.18 \\ 
		$2^{7}$   &2.840e-3 &2.96 &1.961e-2 &2.65 &2.555e-2 &2.32 &2.717e-2 &2.30 &2.718e-2 &2.30 &2.718e-2 &2.30 \\ 
		$2^{8}$   &5.407e-4 &2.94 &2.714e-3 &2.65 &6.946e-3 &2.36 &7.486e-3 &2.33 &7.487e-3 &2.33 &7.487e-3 &2.33 \\ 
		$2^{9}$   &9.946e-5 &2.94 &6.214e-4 &2.50 &1.782e-3 &2.39 &1.955e-3 &2.32 &1.955e-3 &2.32 &1.955e-3 &2.32 \\ 
		$2^{10}$  &1.765e-5 &2.94 &1.425e-4 &2.46 &4.362e-4 &2.49 &4.987e-4 &2.30 &4.988e-4 &2.30 &4.988e-4 &2.30 \\
		$2^{11}$  &3.033e-6 &2.93 &3.263e-5 &2.43 &9.826e-5 &2.53 &1.258e-4 &2.27 &1.259e-4 &2.27 &1.259e-4 &2.27 \\
		$2^{12}$  &5.129e-7 &-    &7.446e-6 &-    &2.111e-5 &-    &3.161e-5 &-    &3.162e-5 &-    &3.162e-5 &-  \\
		\midrule \\
		& & & & & & mesh \eqref{meshShishkin2}& & & & & &\\
		\midrule
		
		$2^{4}$   &1.759e-2 &2.00 &4.723e-2 &1.94 &8.772e-2 &1.88 &1.273e-1 &1.80 &1.277e-1 &1.80 &1.277e-1 &1.80 \\ 
		$2^{5}$   &4.440e-3 &2.00 &1.226e-2 &2.02 &2.367e-2 &1.97 &3.652e-2 &1.95 &3.666e-2 &1.94 &3.666e-2 &1.94 \\ 
		$2^{6}$   &1.102e-3 &2.00 &3.010e-3 &1.97 &6.023e-3 &1.89 &9.479e-3 &1.99 &9.514e-3 &1.99 &9.515e-3 &1.99 \\ 
		$2^{7}$   &2.757e-4 &2.00 &7.696e-4 &2.00 &1.623e-3 &1.65 &2.392e-3 &2.00 &2.401e-3 &2.00 &2.401e-3 &2.00 \\ 
		$2^{8}$   &6.894e-5 &2.00 &1.923e-4 &2.00 &5.140e-4 &1.90 &5.995e-4 &2.00 &6.018e-4 &2.00 &6.019e-4 &2.00  \\ 
		$2^{9}$   &1.723e-5 &2.00 &4.807e-5 &2.00 &1.372e-4 &2.07 &1.499e-4 &2.00 &1.505e-4 &2.00 &1.505e-5 &2.00 \\ 
		$2^{10}$  &4.309e-6 &2.00 &1.201e-5 &2.00 &3.258e-5 &2.01 &3.750e-5 &2.00 &3.764e-5 &2.00 &3.764e-5 &2.00 \\
		$2^{11}$  &1.077e-6 &2.00 &3.004e-6 &2.00 &8.114e-6 &2.03 &9.375e-6 &2.00 &9.411e-6 &2.00 &9.412e-6 &2.00 \\
		$2^{12}$  &2.693e-7 & -   &7.511e-7 &-    &1.985e-6 &-    &2.343e-6 &-    &2.352e-6 &-    &2.353e-6 &- \\
		\midrule \\
		& & & & & & mesh \eqref{meshVulanovic1} & & & & & &\\
		
		\midrule
		
		$2^{4}$   &6.113e-1 &1.98 &1.231e-1 &1.96 &1.859e-1 &1.65 &2.014e-1 &1.63 &2.027e-1 &1.63 &2.028e-1 &1.63 \\ 
		$2^{5}$   &1.546e-2 &1.99 &3.151e-2 &2.09 &5.895e-2 &1.86 &6.497e-2 &1.85 &6.548e-2 &1.85 &6.553e-2 &1.85 \\ 
		$2^{6}$   &3.869e-3 &1.99 &7.395e-3 &2.04 &1.617e-2 &1.94 &1.795e-2 &1.94 &1.810e-2 &1.93 &1.811e-2 &1.93 \\
		$2^{7}$   &9.675e-4 &2.00 &1.792e-3 &2.01 &4.192e-3 &1.99 &4.678e-3 &1.97 &4.719e-3 &1.97 &4.723e-3 &1.97 \\
		$2^{8}$   &2.418e-4 &2.00 &4.439e-4 &2.00 &1.052e-3 &2.06 &1.191e-3 &1.98 &1.201e-3 &1.98 &1.202e-3 &1.98 \\ 
		$2^{9}$   &6.046e-5 &2.00 &1.107e-4 &2.00 &2.551e-4 &2.18 &3.004e-4 &1.99 &3.030e-4 &1.99 &3.033e-4 &1.99 \\
		$2^{10}$  &1.511e-5 &2.00 &2.766e-5 &2.00 &5.531e-5 &2.18 &7.542e-5 &1.99 &7.608e-5 &1.99 &7.614e-5 &1.99 \\
		$2^{11}$  &3.779e-6 &2.00 &6.915e-6 &2.00 &1.219e-5 &2.07 &1.889e-5 &1.99 &1.905e-5 &1.99 &1.907e-5 &1.99 \\
		$2^{12}$  &9.448e-7 &-    &1.728e-6 &-    &2.887e-6 &-    &4.728e-6 &-    &4.769e-6 &-    &4.773e-6 & - \\
		\midrule \\
		& & & & & & mesh \eqref{meshLiseikin1}& & & & & &\\

	    \bottomrule
	\end{tabular}
	\caption{The values of $E_N$ and Ord for the difference scheme \eqref{konst4} on the different meshes}
	\label{table1a}
\end{table*}

\newpage 

\begin{table*}[!h]\centering	\tiny
	\begin{tabular}{c cc cc cc cc cc cc}
		\toprule 
		
		\multicolumn{1}{c}{} 
		& \multicolumn{2}{c}{$2^{-3}$}   
		& \multicolumn{2}{c}{$2^{-5}$} 
		& \multicolumn{2}{c}{$2^{-10}$} 
		& \multicolumn{2}{c}{$2^{-20}$}  
		& \multicolumn{2}{c}{$2^{-30}$}
		& \multicolumn{2}{c}{$2^{-40}$}\\
		
		\cmidrule(r{\tabcolsep}){2-3} 
		\cmidrule(r{\tabcolsep}){4-5} 
		\cmidrule(r{\tabcolsep}){6-7}
		\cmidrule(r{\tabcolsep}){8-9}
		\cmidrule(r{\tabcolsep}){10-11}
		\cmidrule(r{\tabcolsep}){12-13}
		
		\multicolumn{1}{c}{$N$}
		& \multicolumn{1}{c}{$E_n$}
		& \multicolumn{1}{c}{Ord }
		& \multicolumn{1}{c}{$E_n$}
		& \multicolumn{1}{c}{Ord }
		& \multicolumn{1}{c}{$E_n$}
		& \multicolumn{1}{c}{Ord }
		& \multicolumn{1}{c}{$E_n$}
		& \multicolumn{1}{c}{Ord }
		& \multicolumn{1}{c}{$E_n$}
		& \multicolumn{1}{c}{Ord }\\
		\midrule
		
		$2^{4}$   &6.575e-2 &2.99 &1.104e-1 &2.16 &1.272e-1 &2.45 &1.277e-1 &2.46 &1.277e-1 &2.46 &1.278e-1 &2.46 \\ 
		$2^{5}$   &1.609e-2 &2.87 &3.994e-2 &2.67 &4.018e-2 &1.82 &4.016e-2 &1.82 &4.016e-2 &1.82 &4.016e-2 &1.82 \\ 
		$2^{6}$   &3.707e-3 &2.76 &1.018e-2 &2.67 &1.582e-2 &1.95 &1.582e-2 &1.95 &1.582e-2 &1.95 &1.585e-2 &1.95 \\ 
		$2^{7}$   &8.360e-4 &2.68 &2.411e-3 &2.64 &5.520e-3 &1.97 &5.520e-3 &1.97 &5.520e-3 &1.97 &5.520e-3 &1.97 \\ 
		$2^{8}$   &1.861e-4 &2.62 &5.499e-4 &2.52 &1.830e-3 &1.99 &1.830e-3 &1.99 &1.830e-3 &1.99 &1.831e-3 &1.99 \\ 
		$2^{9}$   &4.101e-5 &2.59 &1.289e-4 &2.40 &5.814e-4 &1.78 &5.813e-4 &2.00 &5.813e-4 &2.00 &5.813e-4 &2.00 \\ 
		$2^{10}$  &8.949e-5 &2.56 &3.140e-5 &2.26 &2.046e-4 &1.90 &1.796e-4 &2.00 &1.796e-4 &2.00 &1.797e-4 &2.00 \\
		$2^{11}$  &1.936e-6 &2.53 &8.114e-6 &2.12 &6.572e-5 &2.05 &5.437e-5 &2.00 &5.437e-5 &2.00 &5.439e-5 &2.00\\
		$2^{12}$  &4.172e-7 &-    &2.236e-6 &-    &1.888e-5 &-    &1.618e-5 &-    &1.618e-5 &-   &1.618e-5 &- \\
		\midrule \\
		& & & & & & mesh \eqref{meshShishkin1}& & & & & &\\
		\midrule  
		
		$2^{4}$   &2.009e-1 &2.76 &3.135e-1 &1.84 &3.605e-1 &1.60 &3.682e-1 &1.57 &3.682e-1 &1.57 &3.684e-1 &1.57 \\ 
		$2^{5}$   &5.469e-2 &3.04 &1.315e-1 &2.29 &1.692e-1 &2.04 &1.754e-1 &2.02 &1.754e-1 &2.02 &1.757e-1 &2.02 \\ 
		$2^{6}$   &1.152e-2 &3.03 &4.079e-2 &2.50 &5.944e-2 &2.27 &6.249e-2 &2.24 &6.249e-2 &2.24 &6.250e-2 &2.24 \\ 
		$2^{7}$   &2.243e-3 &2.98 &1.055e-2 &2.56 &1.748e-2 &2.35 &1.860e-2 &2.33 &1.860e-2 &2.33 &1.861e-2 &2.33 \\ 
		$2^{8}$   &4.212e-4 &2.95 &2.514e-3 &2.53 &4.689e-3 &2.36 &5.043e-3 &2.34 &5.043e-3 &2.34 &5.043e-3 &2.34 \\ 
		$2^{9}$   &7.690e-5 &2.93 &5.833e-4 &2.50 &1.204e-3 &2.34 &1.308e-3 &2.32 &1.309e-4 &2.32 &1.310e-4 &2.32 \\ 
		$2^{10}$  &1.373e-5 &2.89 &1.340e-4 &2.46 &3.035e-4 &2.32 &3.331e-4 &2.30 &3.331e-4 &2.30 &3.332e-4 &2.30 \\
		$2^{11}$  &2.440e-6 &2.79 &3.066e-5 &2.44 &7.575e-5 &2.29 &8.399e-5 &2.28 &8.400e-5 &2.28 &8.403e-5 &2.28 \\
		$2^{12}$  &4.476e-7&-    &6.983e-5 &-     &1.881e-5 &-    &2.108e-5 & -   &2.108e-5 &-    &2.109e-5 &-\\
		\midrule \\
		& & & & & & mesh \eqref{meshShishkin2}& & & & & &\\
		\midrule
		
		$2^{4}$   &3.226e-2 &1.95 &7.506e-2 &1.38 &1.855e-1 &2.34 &2.220e-1 &2.52 &2.230e-1 &2.53 &2.230e-1 &2.53 \\ 
		$2^{5}$   &8.342e-3 &1.99 &2.883e-2 &1.86 &3.663e-2 &1.73 &3.852e-2 &1.79 &3.856e-2 &1.79 &3.856e-2 &1.79 \\ 
		$2^{6}$   &2.103e-3 &2.00 &7.910e-3 &1.95 &1.097e-2 &2.01 &1.110e-2 &2.02 &1.110e-2 &2.02 &1.111e-2 &2.02 \\ 
		$2^{7}$   &5.270e-4 &2.00 &2.045e-3 &1.99 &2.716e-3 &2.00 &2.734e-3 &2.00 &2.734e-3 &2.00 &2.736e-3 &2.00 \\ 
		$2^{8}$   &1.318e-4 &2.00 &5.160e-4 &2.00 &6.802e-4 &2.00 &6.846e-4 &2.00 &6.846e-4 &2.00 &6.847e-4 &2.00 \\ 
		$2^{9}$   &3.296e-5 &2.00 &1.295e-4 &2.00 &1.700e-4 &1.85 &1.710e-4 &2.00 &1.710e-4 &2.00 &1.710e-4 &2.00 \\ 
		$2^{10}$  &8.241e-6 &2.00 &3.241e-5 &2.00 &4.703e-5 &1.98 &4.277e-5 &2.00 &4.277e-5 &2.00 &4.278e-5 &2.00 \\
		$2^{11}$  &2.060e-6 &2.00 &8.104e-6 &2.00 &1.196e-5 &1.97 &1.069e-5 &2.00 &1.069e-5 &2.00 &1.071e-5 &2.00 \\
		$2^{12}$  &5.150e-7 &-    &2.026e-6 &-    &3.060e-6 &-    &2.673e-6 & -   &2.673e-6 & -   &2.675e-6 & -  \\
		\midrule \\
		& & & & & & mesh \eqref{meshVulanovic1}& & & & & &\\

		\midrule
		
		$2^{4}$   &6.714e-2 &1.96 &1.358e-1 &1.77 &1.859e-1 &1.65 &2.163e-1 &1.73 &2.271e-1 &1.79 &2.282e-1 &1.80 \\ 
		$2^{5}$   &1.722e-2 &1.99 &3.842e-2 &1.94 &5.897e-2 &1.86 &6.497e-2 &1.85 &6.548e-2 &1.85 &6.553e-2 &1.85 \\ 
		$2^{6}$   &4.322e-3 &1.99 &1.001e-2 &1.98 &1.619e-2 &1.94 &1.795e-2 &1.94 &1.810e-2 &1.93 &1.811e-2 &1.93 \\
		$2^{7}$   &1.081e-3 &1.99 &2.522e-3 &1.99 &4.209e-3 &1.97 &4.678e-3 &1.97 &4.719e-3 &1.97 &4.723e-3 &1.97 \\
		$2^{8}$   &2.703e-4 &1.99 &6.312e-4 &1.99 &1-070e-3 &1.98 &1.191e-3 &1.98 &1.201e-3 &1.98 &1.202e-3 &1.98 \\ 
		$2^{9}$   &6.758e-5 &1.99 &1.578e-4 &1.99 &2.698e-4 &1.99 &3.004e-4 &1.99 &3.030e-4 &1.99 &3.033e-4 &1.99 \\
		$2^{10}$  &1.689e-5 &1.99 &3.946e-5 &1.99 &6.767e-5 &1.99 &7.542e-5 &1.99 &7.608e-5 &1.99 &7.614e-5 &1.99 \\
		$2^{11}$  &4.224e-6 &1.99 &9.866e-6 &1.99 &1.693e-5 &1.99 &1.889e-5 &1.99 &1.905e-5 &1.99 &1.907e-5 &1.99 \\
		$2^{12}$  &1.056e-6 &-    &2.466e-6 &-    &4.235e-6 &-    &4.728e-6 & -   &4.769e-6 &-    &4.773e-6 & -  \\
		\midrule \\
		& & & & & & mesh \eqref{meshLiseikin1}& & & & & &\\
		
		\bottomrule
	\end{tabular}
	\caption{The values of $E_N$ and Ord for the difference scheme \eqref{konst5} on the different meshes}
	\label{table1b}
\end{table*}

\newpage

\begin{table*}[!h]\centering	\tiny
	\begin{tabular}{c cc cc cc cc cc cc}
		\toprule 
		
		\multicolumn{1}{c}{} 
		& \multicolumn{2}{c}{$2^{-3}$}   
		& \multicolumn{2}{c}{$2^{-5}$} 
		& \multicolumn{2}{c}{$2^{-10}$} 
		& \multicolumn{2}{c}{$2^{-20}$}  
		& \multicolumn{2}{c}{$2^{-30}$}
		& \multicolumn{2}{c}{$2^{-40}$}\\
		
		\cmidrule(r{\tabcolsep}){2-3} 
		\cmidrule(r{\tabcolsep}){4-5} 
		\cmidrule(r{\tabcolsep}){6-7}
		\cmidrule(r{\tabcolsep}){8-9}
		\cmidrule(r{\tabcolsep}){10-11}
		\cmidrule(r{\tabcolsep}){12-13}
		
		\multicolumn{1}{c}{$N$}
		& \multicolumn{1}{c}{$E_n$}
		& \multicolumn{1}{c}{Ord }
		& \multicolumn{1}{c}{$E_n$}
		& \multicolumn{1}{c}{Ord }
		& \multicolumn{1}{c}{$E_n$}
		& \multicolumn{1}{c}{Ord }
		& \multicolumn{1}{c}{$E_n$}
		& \multicolumn{1}{c}{Ord }
		& \multicolumn{1}{c}{$E_n$}
		& \multicolumn{1}{c}{Ord }\\
		\midrule
		
		$2^{4}$   &6.809e-2 &3.00 &1.106e-1 &2.21 &1.256e-1 & 2.12&1.279e-1 &2.47 &1.279e-1 &2.47 &1.279e-1 &2.47 \\ 
		$2^{5}$   &1.654e-2 &2.86 &3.907e-3 &2.53 &4.004e-2 &1.81 &4.003e-2 &1.81 &4.003e-2 &1.81 &4.003e-2 &1.81 \\ 
		$2^{6}$   &3.837e-3 &2.73 &1.068e-2 &2.62 &1.581e-2 &1.95 &1.581e-2 &1.95 &1.581e-2 &1.95 &1.581e-2 &1.95 \\ 
		$2^{7}$   &8.771e-4 &2.65 &2.594e-3 &2.72 &5.520e-3 &1.97 &5.519e-3 &1.97 &5.519e-3 &1.97 &5.519e-3 &1.97 \\ 
		$2^{8}$   &1.986e-4 &2.60 &5.658e-4 &2.69 &1.830e-3 &1.99 &1.839e-3 &1.99 &1.830e-3 &2.00 &1.830e-3 &2.00\\ 
		$2^{9}$   &4.447e-5 &2.57 &1.199e-4 &2.65 &5.814e-4 &2.00 &5.813e-4 &2.00 &5.813e-4 &2.00 &5.813e-4 &2.00 \\ 
		$2^{10}$  &9.811e-6 &2.56 &2.526e-5 &2.40 &1.796e-4 &2.00 &1.796e-4 &2.00 &1.796e-4 &2.00 &1.796e-4 &2.00 \\
		$2^{11}$  &2.120e-6 &2.57 &6.013e-6 &2.35 &5.438e-5 &2.00 &5.437e-5 &2.00 &5.437e-5 &2.00 &5.437e-5 &2.00 \\
		$2^{12}$  &4.456e-7 & -   &1.439e-6 &-    &1.618e-6  &-    &1.618e-5 &-    &1.618e-5 &-    &1.618e-5 &- \\
		\midrule \\
		& & & & & & mesh \eqref{meshShishkin1}& & & & & &\\
		\midrule  
		
		$2^{4}$   &2.010e-1 &2.76 &3.135e-1 &1.84 &3.605e-1 &1.60 &3.682e-1 &1.57 &3.682e-1&1.57  &3.682e-1 &1.57 \\ 
		$2^{5}$   &5.470e-2 &3.04 &1.131e-1 &2-29 &1.692e-1 &2.04 &1.754e-1 &2.02 &1.754e-1&2.02  &1.754e-1 &2.02 \\ 
		$2^{6}$   &1.153e-2 &3.03 &4.079e-2 &2.50 &5.940e-2 &2.27 &6.249e-2 &2.24 &6.249e-2 &2.24 &6.249e-2 &2.24 \\ 
		$2^{7}$   &2.244e-3 &2.98 &1.055e-2 &2.56 &1.748e-1 &2.35 &1.860e-2 &2.33 &1.860e-2 &2.33 &1.860e-2 &2.33 \\ 
		$2^{8}$   &4.213e-4 &2.95 &2.514e-3 &2.53 &4.689e-3 &2.36 &5.043e-3 &2.34 &5.043e-3 &2.34 &5.043e-3 &2.34 \\ 
		$2^{9}$   &7.691e-5 &2.93 &5.833e-4 &2.50 &1.204e-3 &2.34 &1.308e-3 &2.32 &1.309e-3 &2.32 &1.309e-3 &2.32 \\ 
		$2^{10}$  &1.373e-5 &2.89 &1.340e-4 &2.46 &3.035e-4 &2.32 &3.331e-4 &2.30 &3.331e-4 &2.30 &3.331e-4 &2.30 \\
		$2^{11}$  &2.440e-6 &2.79 &3.066e-5 &2.44 &7.575e-5 &2.29 &8.399e-5 &2.28 &8.400e-5 &2.28 &8.400e-5 &2.28 \\
		$2^{12}$  &4.477e-7 &-    &6.983e-6 &-    &1.881e-5 & -   &2.108e-5 &-    &2.108e-5 &-    &2.108e-5 &- \\
		\midrule \\
		& & & & & & mesh \eqref{meshShishkin2}& & & & & &\\
		\midrule
		
		$2^{4}$   &2.259e-2 &2.00 &3.944e-2 &1.97 &1.857e-1 &2.34 &2.220e-1 &2.52 &2.230e-1 &2.53 &2.230e-1 &2.53 \\ 
		$2^{5}$   &5.620e-3 &2.00 &1.005e-2 &1.90 &3.664e-2 &1.73 &3.852e-2 &1.79 &3.856e-2 &1.79 &3.856e-2 &1.79 \\ 
		$2^{6}$   &1.398e-3 &2.00 &2.677e-3 &1.99 &1.097e-2 &2.01 &1.111e-2 &2.02 &1.110e-2 &2.02 &1.110e-2 &2.02 \\ 
		$2^{7}$   &3.486e-4 &2.00 &6.733e-4 &1.99 &2.716e-3 &2.00 &2.734e-3 &2.00 &2.734e-3 &2.00 &2.734e-3 &2.00 \\ 
		$2^{8}$   &8.702e-5 &2.00 &1.689e-4 &2.00 &6.802e-4 &2.00 &6.846e-4 &2.00 &6.846e-4 &2.00 &6.846e-4 &2.00 \\ 
		$2^{9}$   &2.173e-5 &2.00 &4.231e-5 &2.00 &1.700e-4 &1.85 &1.710e-4 &2.00 &1.710e-4 &2.00 &1.710e-4 &2.00 \\ 
		$2^{10}$  &5.432e-6 &2.00 &1.057e-5 &2.00 &4.703e-5 &1.98 &4.277e-5 &2.00 &4.277e-5 &2.00 &4.277e-5 &2.00  \\
		$2^{11}$  &1.357e-6 &2.00 &2.643e-6 &2.00 &1.196e-5 &1.97 &1.069e-5 &2.00 &1.069e-5 &2.00 &1.069e-5 &2.00 \\
		$2^{12}$  &3.394e-7 &2.00 &6.608e-7 &-    &3.060e-6 &-    &2.673e-6 &-    &2.673e-6 & -   &2.673e-6 & -    \\
		\midrule \\
		& & & & & & mesh \eqref{meshVulanovic1}& & & & & &\\
		
		\midrule
		
		$2^{4}$   &6.779e-2 &1.96 &1.315e-1 &1.77 &1.859e-1 &1.65 &2.163e-1 &1.73 &2.271e-1 &1.79 &2.202e-1 &1.63 \\ 
		$2^{5}$   &1.730e-2 &1.99 &3.842e-2 &1.94 &5.897e-2 &1.86 &6.497e-2 &1.85 &6.548e-2 &1.85 &6.553e-2 &1.85 \\ 
		$2^{6}$   &4.332e-3 &2.00 &1.001e-2 &1.98 &1.619e-2 &1.94 &1.795e-2 &1.94 &1.810e-2 &1.93 &1.811e-2 &1.93 \\
		$2^{7}$   &1.082e-3 &2.00 &2.522e-3 &1.99 &4.209e-3 &1.97 &4.678e-3 &1.97 &4.719e-3 &1.97 &4.723e-3 &1.97 \\
		$2^{8}$   &2.704e-4 &2.00 &6.312e-4 &1.99 &1.070e-3 &1.98 &1.191e-3 &1.98 &1.201e-3 &1.98 &1.202e-3 &1.98 \\ 
		$2^{9}$   &6.760e-5 &2.00 &1.578e-4 &1.99 &2.698e-4 &1.99 &3.004e-4 &1.99 &3.030e-4 &1.99 &3.033e-4 &1.99 \\
		$2^{10}$  &1.689e-5 &2.00 &3.946e-5 &1.99 &6.767e-5 &1.99 &7.542e-5 &1.99 &7.608e-5 &1.99 &7.614e-5 &1.99 \\
		$2^{11}$  &4.224e-6 &2.00 &9.866e-6 &1.99 &1.693e-5 &1.99 &1.889e-5 &1.99 &1.905e-5 &1.99 &1.907e-5 &1.99 \\
		$2^{12}$  &1.056e-6 &2.00 &2.466e-6 &- &4.235e-6 &- &4.728e-6 &- &4.769e-6 &- &4.773e-6 &- \\
		\midrule \\
		& & & & & & mesh \eqref{meshLiseikin1}& & & & & &\\

		\bottomrule
	\end{tabular}
	\caption{ The values of $E_N$ and Ord for the difference scheme \eqref{konst6} on the different meshes}
	\label{table1c}
\end{table*}

 \begin{example}
 	Let us consider the following boundary--value problem 
 	\begin{equation}\label{problem2a}
 	   -\varepsilon^2y''+y^3+y-2=0,\quad x\in(0,1)
 	\end {equation}
 	\begin{equation}\label{problem2b}
 	   y(0)=-1,\: y(1)=3.
 	\end{equation}
 	For this problem we have that $f_y(x,y)=3y^2+1.$ The exact solution of this problem is unknown.  The reduced problem $y^3+y-2=0$ has the solution $y_R=1,$ and nonlinear system is solve with the initial condition 1.  
 \end{example}

\begin{figure}[!h] \centering
	\includegraphics[scale=0.4]{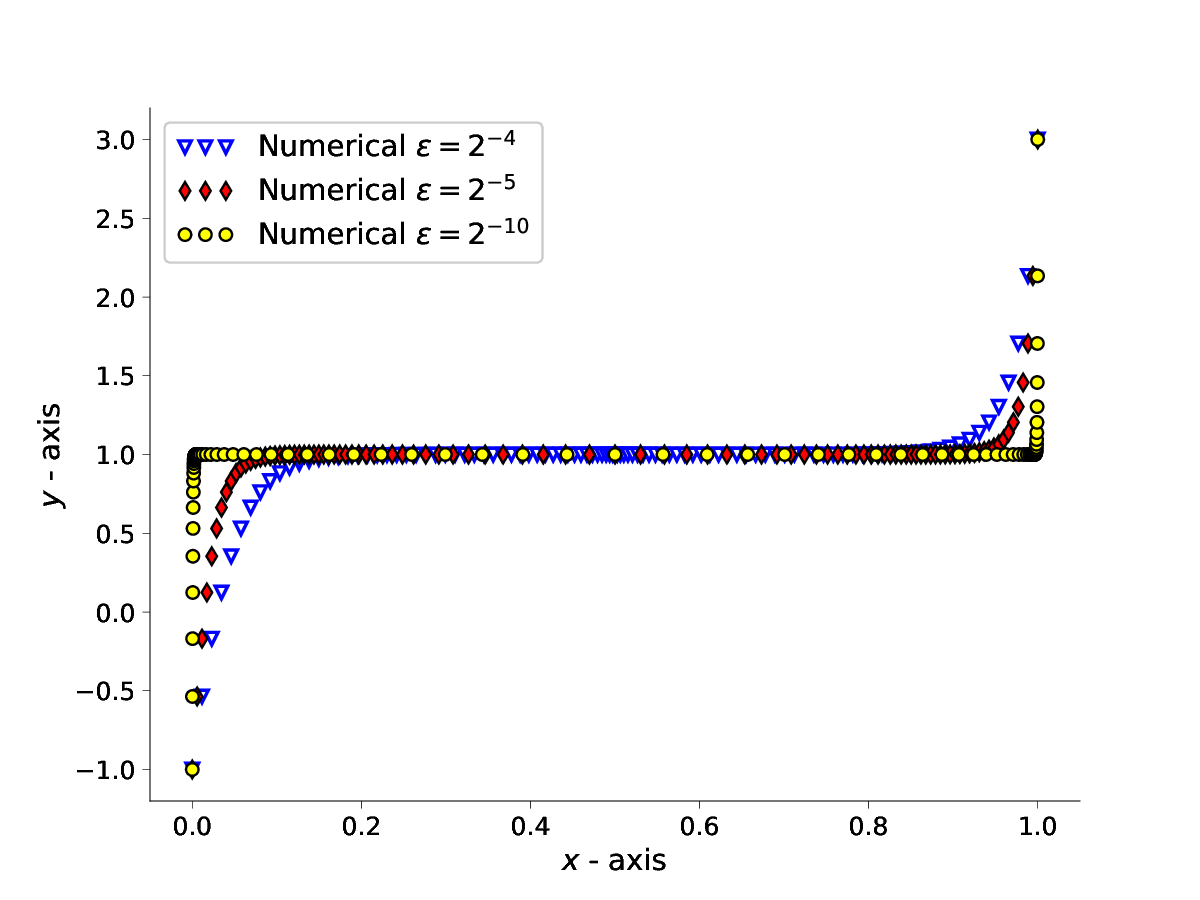} 
	\includegraphics[scale=0.4]{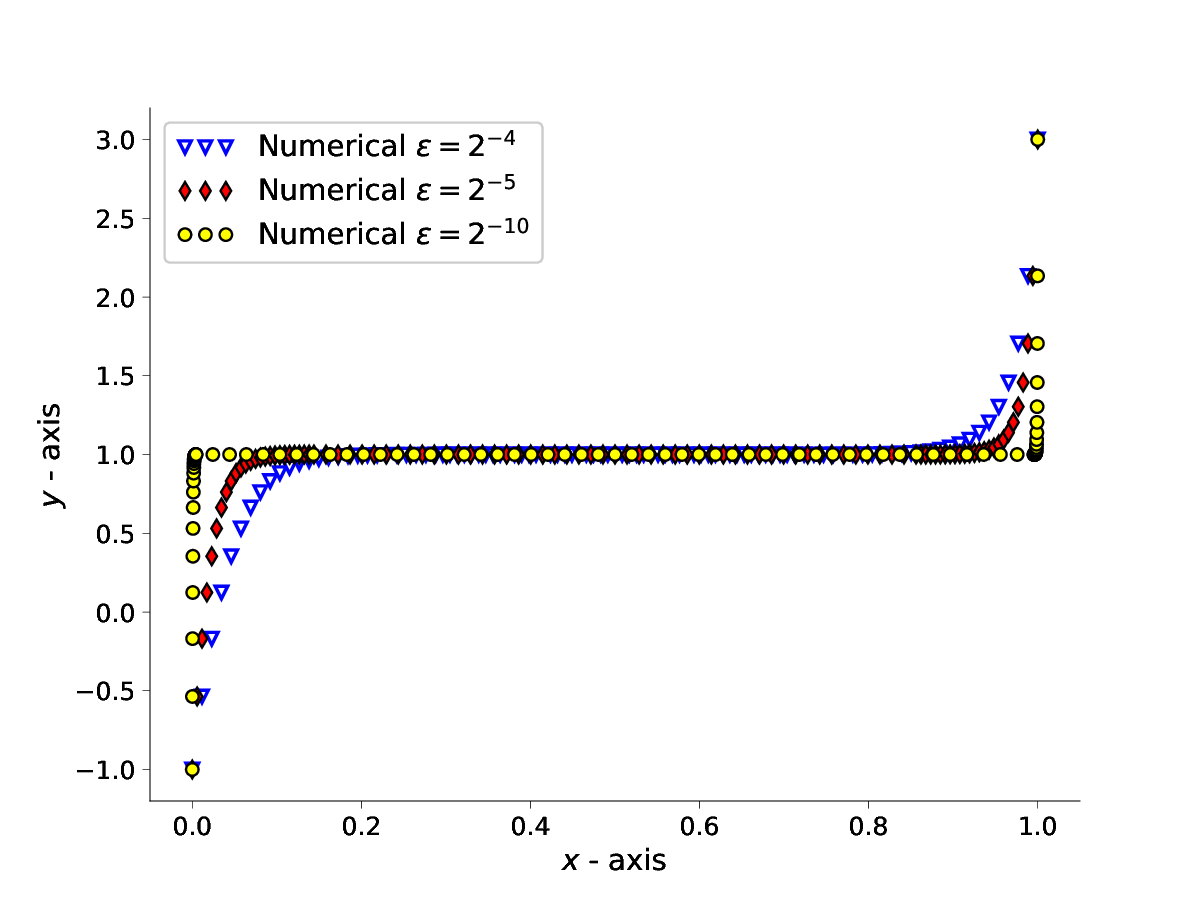} 
	\caption{The graphs of the numerical solutions on modified Shishkin mesh -- (left), on Shishkin mesh -- (right) obtained on the difference scheme \eqref{konst5} for various values of the parameter $\varepsilon$}
	\label{figure2a}
\end{figure}

\newpage

\begin{figure}[!h] \centering
	\includegraphics[scale=0.4]{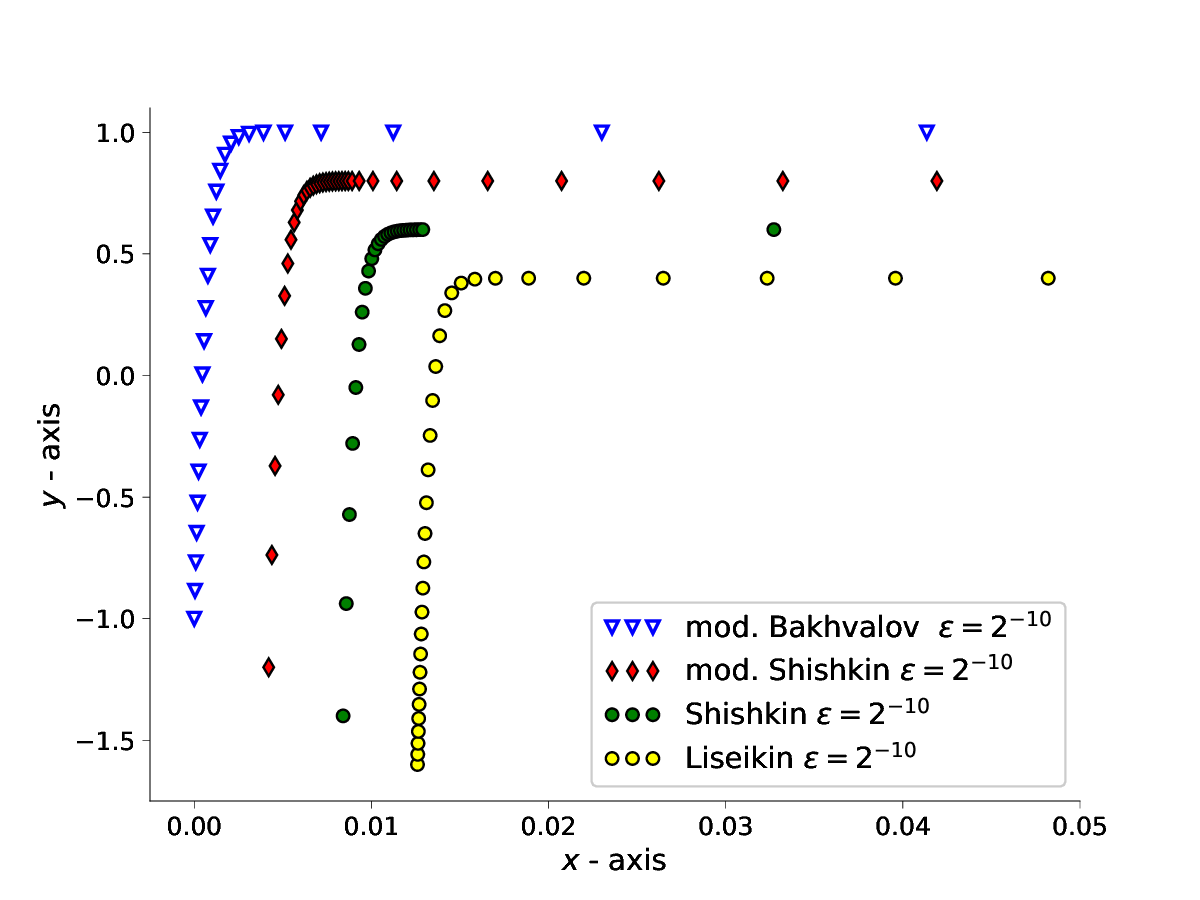}
	\includegraphics[scale=0.4]{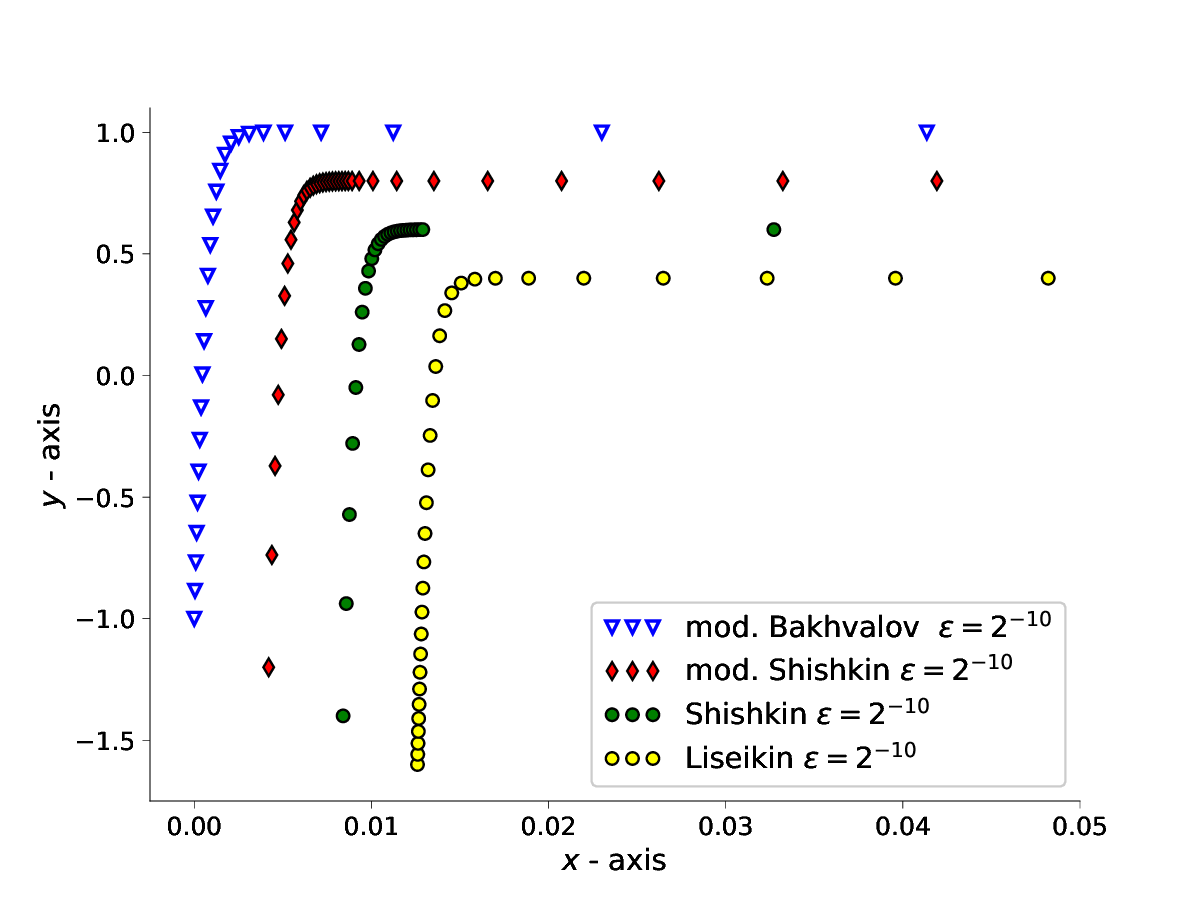}
	\caption{The graphs od enlarged views of the layer near $x=0$ of the exact solutions and the numerical solutions obtained by using the difference scheme \eqref{konst5} -- (right) and the difference scheme \eqref{konst6} -- (left)}
	\label{figure2b}
\end{figure}
The graphics of the numerical solutions, for various values of the parameter $\varepsilon$ are on Figure  \ref{figure2a}, while fragments of these solutions on Figure \ref{figure2b}. The values of $E_N$ and Ord are in Tables \ref{table2a}, \ref{table2b} and \ref{table2c}.

\begin{table*}[!h]\centering	\tiny
	\begin{tabular}{c cc cc cc cc cc cc}
		\toprule 
		
		\multicolumn{1}{c}{} 
		& \multicolumn{2}{c}{$2^{-3}$}   
		& \multicolumn{2}{c}{$2^{-5}$} 
		& \multicolumn{2}{c}{$2^{-10}$} 
		& \multicolumn{2}{c}{$2^{-20}$}  
		& \multicolumn{2}{c}{$2^{-30}$}
		& \multicolumn{2}{c}{$2^{-40}$}\\
		
		\cmidrule(r{\tabcolsep}){2-3} 
		\cmidrule(r{\tabcolsep}){4-5} 
		\cmidrule(r{\tabcolsep}){6-7}
		\cmidrule(r{\tabcolsep}){8-9}
		\cmidrule(r{\tabcolsep}){10-11}
		\cmidrule(r{\tabcolsep}){12-13}
		
		\multicolumn{1}{c}{$N$}
		& \multicolumn{1}{c}{$E_n$}
		& \multicolumn{1}{c}{Ord }
		& \multicolumn{1}{c}{$E_n$}
		& \multicolumn{1}{c}{Ord }
		& \multicolumn{1}{c}{$E_n$}
		& \multicolumn{1}{c}{Ord }
		& \multicolumn{1}{c}{$E_n$}
		& \multicolumn{1}{c}{Ord }
		& \multicolumn{1}{c}{$E_n$}
		& \multicolumn{1}{c}{Ord }\\
		\midrule
		
		$2^{4}$    &1.275e-1&2.15&1.275e-1&2.15&1.275e-1&2.15&1.275e-1&2.15&1.275e-1&2.15&1.275e-1&2.16 \\ 
		$2^{5}$    &4.622e-2&2.32&4.622e-2&2.32&4.622e-2&2.32&4.622e-2&2.32&4.622e-2&2.32&4.620e-2&2.31 \\ 
		$2^{6}$    &1.412e-2&2.03&1.412e-2&2.03&1.412e-2&2.03&1.412e-2&2.03&1.412e-2&2.03&1.412e-2&2.03\\ 
		$2^{7}$    &4.709e-3&2.02&4.709e-3&2.02&4.709e-3&2.02&4.709e-3&2.02&4.709e-3&2.02&4.708e-3&2.02 \\ 
		$2^{8}$    &1.519e-3&2.00&1.519e-3&2.00&1.519e-3&2.00&1.519e-3&2.00&1.519e-3&2.00&1.519e-3&2.00\\ 
		$2^{9}$    &4.794e-4&2.00&4.794e-4&2.00&4.794e-4&2.00&4.794e-4&2.00&4.794e-4&2.00&4.794e-4&2.00 \\ 
		$2^{10}$   &1.477e-4&2.00&1.477e-4&2.00&1.477e-4&2.00&1.477e-4&2.00&1.477e-4&2.00&1.477e-4&2.00\\
		$2^{11}$   &4.466e-5&-   &4.466e-5&-   &4.467e-5&-   &4.466e-5&-   &4.466e-5&-   &4.466e-5&-\\
		$2^{12}$   &        &    &        &    &        &    &        &    &        &    &        &\\
		\midrule \\
		& & & & & & mesh \eqref{meshShishkin1}& & & & & &\\
		\midrule  
		
		$2^{4}$   &1.275e-1&2.15&1.275e-1&2.15&1.275e-1&2.15&1.275e-1&2.15&1.275e-1&2.15&1.275e-1&2.16\\ 
		$2^{5}$   &4.622e-2&2.32&4.622e-2&2.32&4.622e-2&2.32&4.622e-2&2.32&4.622e-2&2.32&4.620e-2&2.31\\ 
		$2^{6}$   &1.412e-2&2.03&1.412e-2&2.03&1.412e-2&2.03&1.412e-2&2.03&1.412e-2&2.03&1.412e-2&2.03\\ 
		$2^{7}$   &4.709e-3&2.02&4.709e-3&2.02&4.709e-3&2.02&4.709e-3&2.02&4.709e-3&2.02&4.708e-3&2.02\\ 
		$2^{8}$   &1.519e-3&2.00&1.519e-3&2.00&1.519e-3&2.00&1.519e-3&2.00&1.519e-3&2.00&1.519e-3&2.00\\ 
		$2^{9}$   &4.794e-4&2.00&4.794e-4&2.00&4.794e-4&2.00&4.794e-4&2.00&4.794e-4&2.00&4.794e-4&2.00 \\ 
		$2^{10}$  &1.477e-4&2.00&1.477e-4&2-00&1.477e-4&2.00&1.477e-4&2.00&1.477e-4&2.00&1.477e-4&2.00\\
		$2^{11}$  &4.466e-5&-   &4.466e-5&-   &4.466e-5&-   &4.466e-5&-   &4.466e-5&-   &4.466e-5&-   \\
		$2^{12}$  &        &    &        &    &        &    &        &    &        &    &        &   \\
		\midrule \\
		& & & & & & mesh \eqref{meshShishkin2}& & & & & &\\
		\midrule
		
	$2^{4}$   &6.605e-2&1.15&6.774e-2&0.67&6.880e-2&0.66&6.880e-2&0.66&6.880e-2&0.66&6.880e-2&0.66\\ 
	$2^{5}$   &2.962e-2&1.77&4.249e-2&1.96&4.350e-2&1.91&4.350e-2&1.91&4.350e-2&1.91&4.350e-2&1.91\\ 
	$2^{6}$   &8.627e-3&1.95&1.084e-2&1.80&1.149e-2&1.83&1.149e-2&1.83&1.149e-3&1.83&1.149e-2&1.83\\ 
	$2^{7}$   &2.217e-3&1.99&3.106e-3&1.99&3.230e-3&1.99&3.230e-3&1.99&3.230e-3&1.99&3.230e-3&1.99\\ 
	$2^{8}$   &5.560e-4&2.01&7.802e-4&2.01&8.104e-4&2.01&8.104e-4&2.01&8.104e-4&2.01&8.104e-4&2.01\\ 
	$2^{9}$   &1.379e-4&2.06&1.931e-4&2.06&2.005e-4&2.06&2.005e-4&2.06&2.005e-4&2.06&2.005e-4&2.06 \\ 
	$2^{10}$  &3.285e-5&2.32&4.605e-5&2.32&4.780e-5&2.32&4.780e-5&2.32&4.780e-5&2.32&4.780e-5&2.32\\
	$2^{11}$  &6.572e-6&-   &9.201e-6&-   &9.550e-6&-   &9.550e-6&-   &9.550e-6&-   &9.550e-6&-\\
	$2^{12}$  &        &    &        &    &        &    &        &    &        &    &        &\\
		\midrule \\
		& & & & & & mesh \eqref{meshVulanovic1}& & & & & &\\
		
		\midrule
		
		$2^{4}$    &3.187e-2&2.06&4.528e-2&1.91&8.023e-2&1.55&1.201e-1&1.88&1.218e-1&1.74&1.219e-1&1.72\\ 
		$2^{5}$    &7.640e-3&2.01&1.204e-2&1.92&2.721e-2&1.90&3.252e-2&1.58&3.624e-2&1.69&3.690e-2&1.71\\ 
		$2^{6}$    &1.891e-3&2.00&3.169e-3&1.99&7.249e-3&1.98&1.086e-2&1.98&1.119e-2&1.90&1.121e-2&1.88\\ 
		$2^{7}$    &4.712e-4&2.00&7.956e-4&1.99&1.829e-3&2.00&2.737e-3&1.97&2.990e-3&1.99&3.030e-3&1.99\\ 
		$2^{8}$    &1.174e-4&2.01&1.989e-4&2.01&4.570e-4&2.01&6.979e-4&2.01&7.487e-4&2.01&7.586e-4&2.01\\ 
		$2^{9}$    &2.900e-5&2.07&4.916e-5&2.07&1.130e-4&2.07&1.726e-4&2.07&1.852e-4&2.06&1.876e-4&2.07 \\ 
		$2^{10}$   &6.905e-6&2.32&1.170e-5&2.32&2.689e-5&2.32&4.109e-5&2.32&4.411e-5&2.32&4.467e-5&2.32\\
		$2^{11}$   &1.381e-6&-   &2.341e-6&-   &5.380e-6&-   &8.219e-6&-   &8.825e-6&-   &8.935e-6&-\\
		$2^{12}$   &        &    &        &    &        &    &        &    &        &    &        &\\
		\midrule \\
		& & & & & & mesh \eqref{meshLiseikin1}& & & & & &\\

		\bottomrule
	\end{tabular}
	\caption{ The values of $E_N$ and Ord for the difference scheme \eqref{konst4} on the different meshes}
	\label{table2a}
\end{table*}

\newpage

\begin{table*}[!h]\centering	\tiny
	\begin{tabular}{c cc cc cc cc cc cc}
		\toprule 
		
		\multicolumn{1}{c}{} 
		& \multicolumn{2}{c}{$2^{-3}$}   
		& \multicolumn{2}{c}{$2^{-5}$} 
		& \multicolumn{2}{c}{$2^{-10}$} 
		& \multicolumn{2}{c}{$2^{-20}$}  
		& \multicolumn{2}{c}{$2^{-30}$}
		& \multicolumn{2}{c}{$2^{-40}$}\\
		
		\cmidrule(r{\tabcolsep}){2-3} 
		\cmidrule(r{\tabcolsep}){4-5} 
		\cmidrule(r{\tabcolsep}){6-7}
		\cmidrule(r{\tabcolsep}){8-9}
		\cmidrule(r{\tabcolsep}){10-11}
		\cmidrule(r{\tabcolsep}){12-13}
		
		\multicolumn{1}{c}{$N$}
		& \multicolumn{1}{c}{$E_n$}
		& \multicolumn{1}{c}{Ord }
		& \multicolumn{1}{c}{$E_n$}
		& \multicolumn{1}{c}{Ord }
		& \multicolumn{1}{c}{$E_n$}
		& \multicolumn{1}{c}{Ord }
		& \multicolumn{1}{c}{$E_n$}
		& \multicolumn{1}{c}{Ord }
		& \multicolumn{1}{c}{$E_n$}
		& \multicolumn{1}{c}{Ord }\\
		\midrule
		
		$2^{4}$    &1.126e-1&2.10&1.127e-1&2.11&1.971e-1&1.98&4.023e-1&1.78&4.023e-1&1.78&4.023e-1&1.78 \\ 
		$2^{5}$    &4.180e-2&2.31&4.180e-2&2.31&7.752e-2&2.19&1.741e-1&2.01&1.741e-1&2.01&1.741e-1&2.01 \\ 
		$2^{6}$    &1.128e-2&2.04&1.282e-2&2.04&2.527e-2&2.17&6.207e-2&2.24&6.207e-2&2.24&6.207e-2&2.24\\ 
		$2^{7}$    &4.256e-3&2.01&4.256e-3&2.01&7.813e-3&2.05&1.852e-2&2.11&1.852e-2&2.11&1.852e-2&2.11\\ 
		$2^{8}$    &1.380e-3&2.00&1.380e-3&2.00&2.471e-3&2.01&5.671e-3&2.03&5.671e-3&2.03&5.671e-3&2.03\\ 
		$2^{9}$    &4.356e-4&2.00&4.356e-4&2.00&7.761e-4&2.00&1.756e-4&2.01&1.756e-3&2.01&1.756e-3&2.01 \\ 
		$2^{10}$   &1.342e-4&2.00&1.342e-4&2.00&2.386e-4&2.00&5.383e-4&2.00&5.383e-4&2.00&5.383e-4&2.00\\
		$2^{11}$   &4.058e-5&-   &4.058e-5&-   &7.216e-5&-   &1.624e-4&-   &1.624e-4&-   &1.624e-4&- \\
		$2^{12}$   &        &    &        &    &        &    &        &    &        &    &&\\
		\midrule \\
		& & & & & & mesh \eqref{meshShishkin1}& & & & & &\\
		\midrule  
		
		$2^{4}$   &1.133e-1&2.11&1.135e-1&2.12&4.023e-1&1.78&4.023e-1&1.78&4.023e-1&1.78&4.023e-1&1.78\\ 
		$2^{5}$   &4.184e-2&2.31&4.191e-2&2.31&1.741e-1&2.01&1.741e-1&2.01&1.741e-1&2.01&1.741e-1&2.01\\ 
		$2^{6}$   &1.282e-2&2.04&1.283e-2&2.04&6.207e-2&2.24&6.207e-2&2.24&6.207e-2&2.24&6.207e-2&2.24\\ 
		$2^{7}$   &4.265e-3&2.01&4.257e-3&2.01&1.852e-2&2.11&1.852e-2&2.11&1.852e-2&2.11&1.852e-2&2.11\\ 
		$2^{8}$   &1.380e-3&2.00&1.380e-3&2.00&5.671e-3&2.03&5.671e-3&2.03&5.671e-3&2.03&5.671e-3&2.03\\ 
		$2^{9}$   &4.356e-4&2.00&4.357e-4&2.00&1.756e-3&2.01&1.756e-3&2.01&1.756e-3&2.01&1.756e-3&2.01 \\ 
		$2^{10}$  &1.342e-4&2.00&1.342e-4&2.00&5.383e-4&2.00&5.383e-4&2.00&5.383e-4&2.00&5.383e-4&2.00\\
		$2^{11}$  &4.058e-5&-   &4.058e-5&-   &1.624e-4&-   &1.624e-4&-   &1.624e-4&-   &1.624e-4&-  \\
		$2^{12}$  &        &    &        &    &        &    &        &    &        &    &&\\
		\midrule \\
		& & & & & & mesh \eqref{meshShishkin2}& & & & & &\\
		\midrule
		
		$2^{4}$   &1.130e-1&1.51&2.566e-1&1.52&5.689e-1&2.28&6.267e-1&2.37&6.285e-1&2.37&6.285e-1&\\ 
		$2^{5}$   &3.967e-2&1.75&8.928e-2&1.85&1.170e-1&1.76&2.207e-1&1.80&1.208e-1&1.80&1.208e-1&\\ 
		$2^{6}$   &1.179e-2&1.96&2.463e-2&1.95&3.450e-2&2.00&3.453e-2&2.00&3.453e-2&2.00&3.453e-2&\\ 
		$2^{7}$   &3.018e-3&1.99&6.357e-3&1.98&8.592e-3&1.99&8.592e-3&1.99&8.593e-3&1.99&8.593e-3&\\ 
		$2^{8}$   &7.577e-4&2.01&1.608e-3&2.01&2.150e-3&2.01&2.150e-3&2.01&2.150e-3&2.01&2.150e-3&\\ 
		$2^{9}$   &1.878e-4&2.06&3.992e-4&2.06&5.310e-3&2.07&5.311e-4&2.07&5.311e-4&2.06&5.311e-4& \\ 
		$2^{10}$  &4.476e-5&2.32&9.515e-5&2.32&1.264e-4&2.32&1.264e-4&2.32&1.265e-4&2.32&1.265e-4&\\
		$2^{11}$  &8.954e-6&-   &1.904e-5&-   &2.530e.5&-   &2.527e-5&-   &2.530e-5&-   &2.530e-5&\\
		$2^{12}$  &        &    &        &    &        &    &        &    &        &    &        &\\
		\midrule \\
		& & & & & & mesh \eqref{meshVulanovic1}& & & & & &\\
		
		\midrule
		
		$2^{4}$    &3.977e-2&2.02&5.024e-2&1.99&1.266e-1&2.26&2.154e-1&2.46&2.458e-1&2.44&2.563e-1&2.43\\ 
		$2^{5}$    &9.801e-3&2.00&1.256e-2&2.98&2.638e-2&2.08&3.894e-2&2.42&4.514e-2&2.62&4.751e-2&2.69\\ 
		$2^{6}$    &2.438e-3&2.00&3.169e-3&1.99&6.215e-3&2.01&7.242e-3&2.03&7.322e-3&2.03&7.335e-3&2.03\\ 
		$2^{7}$    &6.084e-4&2.00&7.935e-4&2.00&1.536e-3&2.00&1.772e-3&2.01&1.786e-3&2.01&1.787e-3&2.01\\ 
		$2^{8}$    &1.516e-4&2.01&1.979e-4&2.01&3.821e-4&2.01&4.440e-4&2.01&4.434e-4&2.01&4.436e-4&2.01\\ 
		$2^{9}$    &3.746e-5&2.07&4.891e-5&2.07&9.435e-5&2.07&1.086e-4&2.07&1.094e-4&2.07&1.095e-4&2.07 \\ 
		$2^{10}$   &8.919e-6&2.32&1.164e-5&2.32&2.246e-5&2.32&2.585e-5&2.32&2.605e-5&2.32&2.606e-5&2.32\\
		$2^{11}$   &1.783e-6&-   &2.329e-6&-   &4.492e-6&-   &5.171e-6&-   &5.210e-6&  - &5.213e-6&-\\
		$2^{12}$   &        &    &        &    &        &    &        &     &        &         &  &\\
		\midrule \\
		& & & & & & mesh \eqref{meshLiseikin1}& & & & & &\\

		\bottomrule
	\end{tabular}
	\caption{The values of $E_N$ and Ord for the difference scheme \eqref{konst5} on the different meshes}
	\label{table2b}
\end{table*}

\newpage

\begin{table*}[!h]\centering	\tiny
	\begin{tabular}{c cc cc cc cc cc cc}
		\toprule 
		
		\multicolumn{1}{c}{} 
		& \multicolumn{2}{c}{$2^{-3}$}   
		& \multicolumn{2}{c}{$2^{-5}$} 
		& \multicolumn{2}{c}{$2^{-10}$} 
		& \multicolumn{2}{c}{$2^{-20}$}  
		& \multicolumn{2}{c}{$2^{-30}$}
		& \multicolumn{2}{c}{$2^{-40}$}\\
		
		\cmidrule(r{\tabcolsep}){2-3} 
		\cmidrule(r{\tabcolsep}){4-5} 
		\cmidrule(r{\tabcolsep}){6-7}
		\cmidrule(r{\tabcolsep}){8-9}
		\cmidrule(r{\tabcolsep}){10-11}
		\cmidrule(r{\tabcolsep}){12-13}
		
		\multicolumn{1}{c}{$N$}
		& \multicolumn{1}{c}{$E_n$}
		& \multicolumn{1}{c}{Ord }
		& \multicolumn{1}{c}{$E_n$}
		& \multicolumn{1}{c}{Ord }
		& \multicolumn{1}{c}{$E_n$}
		& \multicolumn{1}{c}{Ord }
		& \multicolumn{1}{c}{$E_n$}
		& \multicolumn{1}{c}{Ord }
		& \multicolumn{1}{c}{$E_n$}
		& \multicolumn{1}{c}{Ord }\\
		\midrule
		
		$2^{4}$   &1.126e-1&2.10&1.127e-1&2.11&1.971e-1&1.98&4.023e-1&1.78&4.023e-1&1.78&4.022e-1&1.78 \\ 
		$2^{5}$   &4.180e-2&2.31&4.180e-2&2.31&7.752e-2&2.19&1.741e-1&2.01&1.741e-1&2.01&1.741e-1&2.01 \\ 
		$2^{6}$   &1.282e-2&2.04&1.282e-2&2.04&2.527e-2&2.17&6.207e-2&2.24&6.207e-1&2.24&6.206e-2&2.24\\ 
		$2^{7}$   &4.256e-3&2.01&4.256e-3&2.01&7.813e-3&2.05&1.852e-2&2.11&1.852e-2&2.11&1.851e-2&2.11 \\ 
		$2^{8}$   &1.380e-4&2.00&1.380e-3&2.00&2.471e-3&2.01&5.671e-3&2.03&5.671e-3&2.03&5.673e-3&2.03\\ 
		$2^{9}$   &4.357e-4&2.00&4.357e-4&2.00&7.761e-4&2.00&1.756e-3&2.01&1.756e-3&2.01&1.756e-3&2.01 \\ 
		$2^{10}$  &1.342e-4&2.00&1.342e-4&2.00&2.387e-4&2.00&5.383e-4&2.00&5.383e-4&2.00&5.383e-4&2.00\\
		$2^{11}$  &4.058e-5&2.00&4.058e-5&-   &7.216e-5&-   &1.624e-4&-   &1.624e-4&-   &1.624e-4&-\\
		\midrule \\
		& & & & & & mesh \eqref{meshShishkin1}& & & & & &\\
		\midrule  
		
		$2^{4}$   &1.132e-1&2.11&1.135e-1&2.11&1.965e-1&1.97&4.023e-1&1.78&4.023e-1&1.78&4.022e-1&1.78\\ 
		$2^{5}$   &4.184e-2&2.31&4.191e-2&2.31&7.752e-2&2.19&1.741e-1&2.01&1.741e-1&2.01&1.741e-1&2.01\\ 
		$2^{6}$   &1.282e-2&2.04&1.283e-2&2.04&2.527e-2&2.17&6.207e-2&2.24&6.207e-2&2.24&6.206e-2&2.24\\ 
		$2^{7}$   &4.256e-3&2.01&4.257e-3&2.01&7.813e-3&2.05&1.852e-2&2.11&1.852e-2&2.11&1.851e-2&2.11\\ 
		$2^{8}$   &1.380e-3&2.00&1.380e-3&2.00&2.471e-3&2.01&5.671e-3&2.03&5.671e-3&2.03&5.673e-3&2.03 \\ 
		$2^{9}$   &4.357e-4&2.00&4.357e-4&2.00&7.761e-4&2.00&1.756e-3&2.01&1.756e-3&2.01&1.756e-3&2.01\\
		$2^{10}$  &1.342e-4&2.00&1.342e-4&2.00&2.386e-4&2.00&5.831e-4&2.00&5.383e-4&2.00&5.383e-4&2.00\\
		$2^{11}$  &4.058e-5&-   &4.058e-5&-   &7.216e-5&-   &1.624e-4&-   &1.624e-4&-   &1.624e-4&-  \\
		\midrule \\
		& & & & & & mesh \eqref{meshShishkin2}& & & & & &\\
		\midrule
		
		$2^{4}$   &1.193e-1&1.58&2.581e-1&1.53&5.689e-1&2.28&6.267e-1&2.37&6.285e-1&2.37&6.285e-1&2.37\\ 
		$2^{5}$   &3.991e-2&1.75&8.934e-2&1.85&1.170e-1&1.76&1.207e-1&1.80&1.208e-1&1.80&1.208e-1&1.80\\ 
		$2^{6}$   &1.181e-2&1.96&2.463e-2&1.95&3.450e-2&2.00&3.453e-2&2.00&3.453e-2&2.00&3.453e-2&2.00\\ 
		$2^{7}$   &3.020e-3&1.99&6.357e-3&1.98&8.592e-3&1.99&8.592e-3&1.99&8.593e-3&1.99&8.593e-3&1.99\\ 
		$2^{8}$   &7.580e-4&2.01&1.608e-3&2.01&2.150e-3&2.01&2.150e-3&2.01&2.150e-3&2.01&2.150e-3&2.01\\ 
		$2^{9}$   &1.879e-4&2.06&3.992e-4&2.06&5.310e-4&2.07&5.311e-4&2.07&5.311e-4&2.06&5.311e-4&2.06 \\ 
		$2^{10}$  &4.771e-5&2.32&9.513e-5&2.32&1.264e-4&2.32&1.264e-4&2.32&1.265e-4&2.32&1.265e-4&2.32\\
		$2^{11}$  &8.955e-5&-   &1.904e-5&-   &2.530e-5&    &2.527e-5&-   &2.530e-5&-   &2.530e-5&-\\
		\midrule \\
		& & & & & & mesh \eqref{meshVulanovic1}& & & & & &\\
		
		\midrule
		
		$2^{4}$   &4.005e-1&2.05&5.524e-2&1.95&1.266e-1&2.26&2.154e-1&2.46&2.458e-1&2.44&2.563e-1&2.43\\ 
		$2^{5}$   &9.612e-3&1.99&1.419e-2&2.06&2.639e-2&2.08&3.894e-2&2.42&4.514e-2&2.62&4.751e-2&2.69\\ 
		$2^{6}$   &2.414e-3&1.99&3.397e-3&2.04&6.216e-3&2.01&7.242e-3&2.03&7.322e-3&2.03&7.335e-3&2.03\\ 
		$2^{7}$   &6.055e-4&2.00&8.220e-4&2.02&1.536e-3&2.00&1.772e-3&2.01&1.786e-3&2.01&1.787e-3&2.01\\ 
		$2^{8}$   &1.512e-4&2.01&2.014e-4&2.02&3.821e-4&2.01&4.400e-4&2.01&4.434e-4&2.01&4.436e-4&2.01\\ 
		$2^{9}$   &3.741e-5&2.06&4.933e-5&2.07&9.435e-5&2.07&1.086e-4&2.07&1.094e-4&2.07&1.095e-4&2.07 \\ 
		$2^{10}$  &8.914e-6&2.32&1.169e-5&2.32&2.246e-5&2.32&2.585e-5&2.32&2.605e-5&2.32&2.606e-5&2.32\\
		$2^{11}$  &1.783e-6&-   &2.335e-6&-   &4.492e-6&-   &5.171e-6&-   &5.210e-6&-   &5.213e-6&-\\
		\midrule \\
		& & & & & & mesh \eqref{meshLiseikin1}& & & & & &\\

		\bottomrule
	\end{tabular}
	\caption{The values of $E_N$ and Ord for the difference scheme \eqref{konst6} on the different meshes}
	\label{table2c}
\end{table*}

\paragraph{The analysis of the presented numerical results} 

The numerical methods deployed in this paper were tested on two test problems. In order to confirm the theoretical results, we plotted various graphs and calculated the maximum nodal errors $E_N$ along with the corresponding rates of convergence $\text{Ord}$.Figure \ref{figure1a} presents the numerical and exact solutions to problem \eqref{problem1a}--\eqref{problem1b}, while Figure \ref{figure2a} shows the numerical solutions to problem \eqref{problem2a}--\eqref{problem2b}. The formation of boundary layers depending on the value of the singular perturbation parameter $\varepsilon$ is clearly visible, as is the point distribution representing the numerical solution. These mesh nodes are clustered as expected for the standard and modified Shishkin meshes. Furthermore, Figure \ref{figure1a} demonstrates that the error deviation of the numerical solution from the exact solution fully agrees with the theoretical estimates. Figure \ref{figure1b} shows a close-up view of the numerical and exact solutions near the endpoint $x=0,$ whereas Figure \ref{figure2b} provides a close-up view of the numerical solutions alone. While all mesh nodes are appropriately distributed, it is worth noting that the points generated using the comprehensive Liseikin grid exhibit the most suitable resolution within the layer region.Tables \ref{table1a}--\ref{table2c} present the calculated values of $E_n$ and $\text{Ord}$. Tables \ref{table1a} and \ref{table2a} contain the results obtained using the difference scheme \eqref{konst4} from \cite{samir2026fitted}, whereas the remaining tables report the values computed by the difference schemes proposed in this paper. All numerical results align with the theoretical predictions and fall within the expected bounds.

\section{Conclusion }

In this paper, we propose a discretization for a semilinear reaction--diffusion one--dimensional boundary--value problem. A difference scheme is constructed, and its $\varepsilon$--uniform convergence of order 2 on a modified Shishkin mesh is established. Furthermore, to simplify the theoretical analysis and implementation, a first modified scheme is introduced. Its parameter-uniform convergence with respect to the perturbation parameter $\varepsilon$ is proven to be of order 1 on the standard Shishkin mesh and order 2 on the modified Shishkin mesh. Our primary goal is achieved through the construction of a second modification, which yields second-order uniform convergence on the standard Shishkin mesh. Finally, numerical experiments are presented. All three constructed difference schemes are tested on four layer--adapted meshes, and the results fully confirm the theoretical findings.

The starting point of this work was the approach presented in a previous paper by the authors. That method combines fitted operator and fitted mesh techniques. However, such a combination leads to a highly complex analysis, as demonstrated in the aforementioned study. To circumvent these analytical difficulties, the initial difference scheme was simplified in two successive steps.

Consequently, the theoretical analysis was simplified, the expected order of convergence was preserved, and, as evidenced by the numerical experiments, these simplifications did not compromise the performance of the proposed methods. Ultimately, this implies that for such problems, applying a standard central difference scheme on an appropriate layer--adapted mesh is sufficient.

\nocite{*}

\printbibliography

\end{document}